\documentclass[11pt]{article}
\usepackage[a4paper,margin=1in]{geometry}
\usepackage{amsmath,amssymb,amsthm,mathtools,bm}
\usepackage{graphicx}
\usepackage{subfigure}
\usepackage{booktabs,multirow,array}
\usepackage{algorithm}
\usepackage{algpseudocode}
\usepackage{enumitem}
\usepackage{cite}
\usepackage{xcolor}
\usepackage{hyperref}
\hypersetup{colorlinks=true,linkcolor=blue,citecolor=blue,urlcolor=blue}

\newtheorem{theorem}{Theorem}[section]
\newtheorem{lemma}[theorem]{Lemma}
\newtheorem{definition}{Definition}[section]
\newtheorem{proposition}[theorem]{Proposition}
\newtheorem{remark}[theorem]{Remark}
\newtheorem{example}{Example}[section]
\newcommand{\A}{\mathcal A}
\newcommand{\X}{\mathcal X}
\newcommand{\B}{\mathcal B}
\newcommand{\R}{\mathcal R}

\newcommand{\I}{\mathcal I}
\newcommand{\G}{\mathcal G}

\newcommand{\norm}[1]{\left\|#1\right\|}
\newcommand{\ip}[2]{\left\langle #1,#2\right\rangle}

\newcommand{\RSE}{\mathrm{RSE}}
\newcommand{\PSNR}{\mathrm{PSNR}}
\newcommand{\bcirc}{\operatorname{bcirc}}

\newcommand{\insertfigure}[2][]{%
  \IfFileExists{#2}{\includegraphics[#1]{#2}}{%
    \fbox{\parbox[c][0.20\textheight][c]{0.88\linewidth}{\centering
    Figure file not found: \texttt{\detokenize{#2}}\\[2mm]
    Copy the corresponding experimental figure into the \texttt{figures/} folder.}}}}

\title{\bf Greedy residual Kaczmarz methods for tensor linear systems under the t-product}
\author{Yuhan Li\\
Department of Mathematics, College of Sciences, Northeastern University,\\
Shenyang, 110819, China, Email: liyh@mail.neu.edu.cn,\\
Hailong Shen\\
Department of Mathematics, College of Sciences, Northeastern University,\\
Shenyang, 110819, China, Email: hailong\_shen@126.com,\\
Xinhui Shao\\
Department of Mathematics, College of Sciences, Northeastern University, \\
Shenyang, 110819, China, Email: xinhui1002@126.com,\\
Jun-Feng Yin\footnote{Corresponding author. This work is subsidized by NSFC(No.\ 11971354).}\\
School of Mathematical Sciences, Tongji University,\\
 N.O. 1239, Siping Road, Shanghai, 200092\\
Email: yinjf@tongji.edu.cn.}
\date{}

\begin{document}
\maketitle

\begin{abstract}
A class of greedy residual tensor Kaczmarz methods is proposed for solving tensor linear equations with t-product. A heap-based greedy strategy is employed to identify the tensor rows with the largest residual energies at each iteration without requiring full sorting, while the number of selected rows is adaptively determined by balancing the captured residual energy and the estimated computational cost. The convergence properties of the proposed method are investigated by theoretical analyses, and an upper bound of the convergence rate of the proposed method is given. Furthermore, an adaptive heavy-ball acceleration mechanism is incorporated to utilize information from previous iterates and further enhance the convergence behavior. Numerical experiments are conducted to verify the efficiency of the proposed method in terms of the number of iteration steps and computation time.
\end{abstract}


\section{Introduction}
Consider the third-order consistent tensor linear equations
\begin{equation}\label{eq:t-product-linear-system}
\mathcal{A} * \mathcal{X} = \mathcal{B},
\end{equation}
where $\mathcal{A} \in \mathbb{R}^{m\times\ell\times n_3}$, $\mathcal{X} \in \mathbb{R}^{\ell\times p\times n_3}$, $\mathcal{B} \in \mathbb{R}^{m \times \ell \times n_3}$ and $*$ denotes the t-product introduced by Kilmer and Martin \cite{Kilmer2011}, which plays an important role in high-dimensional data mining and computing \cite{Kilmer2013, Castillo2025}. T-product has been widely used in image reconstruction \cite{Ke2026, An2025}, video analysis \cite{Chen2026, 2Li2026} and tensor completion \cite{Qin2022, Mo2024}.

Kaczmarz methods are classical row-action iteration methods for solving
large-scale consistent linear systems. Their randomized forms and block variants have
been extensively investigated, including randomized block projection
methods \cite{Needell2015, Xiao2024, An2025}, extended and sparse schemes \cite{Wang2025a, Wang2025b}, and methods for nonlinear \cite{Ye2024, Xiao2025} or linearly constrained problems \cite{Wang2023,Ye2026a}. Greedy and sampling strategies have
also been developed to improve the efficiency of the Kaczmarz methods, including the sampling Kaczmarz--Motzkin method \cite{DeLoera2017} and its variants, as well as residual-based \cite{Li2026} and surrogate-hyperplane approaches \cite{Dong2025,Dong2024}.

The randomized Kaczmarz method was first adapted to consistent tensor
linear systems under the t-product by Ma and Molitor
\cite{MaMolitor2022}. The sketch-and-project framework has also been extended to tensor linear systems under the t-product \cite{Tang2023,Tang2026}. Other extended directions include regularized tensor recovery  Kaczmarz methods \cite{Zhang2024}, randomized extended Kaczmarz methods for inconsistent systems \cite{An2025, HuangZhong2024}, factorized tensor systems \cite{Castillo2025}, randomized coordinate descent, and
high-order tensor recovery \cite{ChenQin2021}. Further tensor Kaczmarz-type algorithms have been proposed using sampling, greedy residual selection \cite{Wang2024, Zhang2024}, and block updates \cite{Zhong2024}.

Momentum techniques provide another way to improve iteration methods.
Polyak's heavy-ball method is a classical acceleration strategy
\cite{Polyak1964}, and adaptive heavy-ball ideas have been investigated
for ill-posed inverse problems and tensor systems
\cite{JinHuang2024,Liao2024}. These developments motivate the
construction of tensor iterations that combine informative residual
selection with a momentum mechanism.

In this paper, a class of greedy residual tensor Kaczmarz methods (GRTK) is developed for consistent tensor linear systems under the t-product. At each iteration, a heap-based strategy identifies the $q_k$ largest row-wise residual energies, where $q_k$ is adaptively determined by balancing the captured residual energy and the estimated computational cost. The corresponding horizontal slices are assembled into a row-sparse residual tensor, to which the adjoint tensor is applied to obtain a composite correction direction. A scalar step length is then determined by the ratio of the selected residual energy to the squared Frobenius norm of the composite correction direction. This leads to an explicit update that can be interpreted as an orthogonal projection onto an iteration-dependent surrogate hyperplane, without requiring the Moore--Penrose inverse of the selected block operator. Linear convergence of the proposed method is established, together with a convergence estimate in terms of the cumulative estimated computational cost. Furthermore, an adaptive heavy-ball acceleration mechanism is incorporated to enhance the convergence behavior. Numerical experiments are conducted to verify the efficiency of the proposed method in terms of iteration counts and computation time.

The remainder of this paper is organized as follows. The
basic definitions and properties of the t-product are reviewed in Section \ref{S2}. The
two greedy residual tensor Kaczmarz methods with adaptive row selection are established and their convergence properties are studied in Section \ref{S3}. Numerical experiments are reported in Section \ref{S4}. Finally, some conclusions are concluded in Section \ref{S5}.

\section{Preliminaries}\label{S2}
Throughout this paper, calligraphic capital letters denote
third-order tensors, capital letters denote matrices, and
lowercase letters denote scalars. We consider real-valued
third-order tensors under the t-product framework.

For a tensor
$\mathcal A\in\mathbb R^{m\times\ell\times n_3}$,
let $\mathcal A^{(j)}=\mathcal A(:,:,j)$ denote its
$j$th frontal slice. For a third-order tensor
$\mathcal A\in\mathbb R^{m\times\ell\times n_3}$,
its block-circulant matrix is defined by
\begin{equation*}
\operatorname{bcirc}(\mathcal A)
=
\begin{pmatrix}
\mathcal A^{(1)} & \mathcal A^{(n_3)} & \cdots &
\mathcal A^{(2)}\\
\mathcal A^{(2)} & \mathcal A^{(1)} & \cdots &
\mathcal A^{(3)}\\
\vdots & \vdots & \ddots & \vdots\\
\mathcal A^{(n_3)} & \mathcal A^{(n_3-1)} & \cdots &
\mathcal A^{(1)}
\end{pmatrix}.
\end{equation*}
For a tensor
$\mathcal X\in\mathbb R^{\ell\times p\times n_3}$,
the operators $\operatorname{unfold}$ and
$\operatorname{fold}$ are defined by
\begin{equation*}
\operatorname{unfold}(\mathcal X)
=
\begin{pmatrix}
\mathcal X^{(1)}\\
\mathcal X^{(2)}\\
\vdots\\
\mathcal X^{(n_3)}
\end{pmatrix},
\qquad
\operatorname{fold}(\operatorname{unfold}(\mathcal X))
=\mathcal X.
\end{equation*}
\begin{definition}
(t-product \cite{Kilmer2011})
The t-product of above tensor
$\mathcal A\in\mathbb R^{m\times\ell\times n_3}$
and
$\mathcal X\in\mathbb R^{\ell\times p\times n_3}$
is defined as
\begin{equation*}
\mathcal A*\mathcal X
=
\operatorname{fold}
\left(
\operatorname{bcirc}(\mathcal A)
\operatorname{unfold}(\mathcal X)
\right).
\label{eq:tproduct}
\end{equation*}  
\end{definition}

Consequently, the t-product satisfies
\begin{equation*}
\operatorname{unfold}(\mathcal A*\mathcal X)
=
\operatorname{bcirc}(\mathcal A)
\operatorname{unfold}(\mathcal X).
\label{eq:unfold-product}
\end{equation*}

The transpose of a tensor is denoted by $\mathcal A^T$.
It is obtained by transposing each frontal slice and
reversing the order of the transposed frontal slices
from the second to the last. In particular, the
block-circulant representation satisfies
\begin{equation*}
\operatorname{bcirc}(\mathcal A^T)
=
\operatorname{bcirc}(\mathcal A)^T.
\label{eq:bcirc-transpose}
\end{equation*}

For compatible tensors, the following adjoint identity holds:
\begin{equation*}
(\mathcal A*\mathcal X)^T
=
\mathcal X^T*\mathcal A^T.
\label{eq:tproduct-transpose}
\end{equation*}

\begin{definition}(The Frobenius inner product)
The Frobenius inner product of two real-valued
tensors $\mathcal A$ and $\mathcal B$ of the same size
are defined by
\begin{equation*}
\langle\mathcal A,\mathcal B\rangle
=
\sum_{i,j,k}A_{ijk}B_{ijk}.
\label{eq:tensor-inner-product}
\end{equation*}
where $A_{ijk}$ and $B_{ijk}$ denote the $(i,j,k)$-th
entries of $\mathcal A$ and $\mathcal B$, respectively, i.e., $A_{ijk} = (\mathcal{A})_{ijk}, B_{ijk} = (\mathcal{B})_{ijk} $.
\end{definition}

\begin{definition}
     (The Frobenius norm)
     The Frobenius norm of two real-valued
tensors $\mathcal A$ and $\mathcal B$ of the same size
are defined by
\begin{equation*}
\|\mathcal A\|_F
=
\sqrt{\langle\mathcal A,\mathcal A\rangle}=\sqrt{\sum_{ijk} |A_{ijk}|^2}.
\label{eq:tensor-Frobenius norm}
\end{equation*}
where $A_{ijk}$ denotes the $(i,j,k)$-th
entries of $\mathcal A$, i.e., $A_{ijk} = (\mathcal{A})_{ijk}$.
\end{definition}

\begin{definition}
(tensor spectral norm)  The tensor spectral norm of a tensor
$\mathcal A\in\mathbb R^{m\times\ell\times n_3}$ is defined as
\begin{equation*}
\|\mathcal A\|_2
=
\|\operatorname{bcirc}(\mathcal A)\|_2.
\label{eq:tensor-spectral-norm}
\end{equation*}  
\end{definition}

By the block-circulant representation, the t-product
satisfies the adjoint identity
\begin{equation*}
\langle\mathcal A*\mathcal X,\mathcal B\rangle
=
\langle\mathcal X,\mathcal A^T*\mathcal B\rangle.
\label{eq:adjoint}
\end{equation*}
Moreover, the following norm inequality holds:
\begin{equation*}
\|\mathcal A*\mathcal X\|_F
\leq
\|\mathcal A\|_2\|\mathcal X\|_F.
\label{eq:product-norm}
\end{equation*}

Another important property of the t-product is its
separability with respect to the first tensor mode.
In particular,
\begin{equation*}
(\mathcal A*\mathcal X)_{i,:,:}
=
\mathcal A_{i,:,:}*\mathcal X,
\qquad i=1,\ldots,n_1.
\label{eq:row-separability}
\end{equation*}
Thus, a tensor linear system can be regarded as a
collection of row-oriented tensor equations.

\begin{definition}
(The Moore--Penrose inverse) The Moore--Penrose inverse of a tensor $\mathcal A\in\mathbb R^{m\times\ell\times n_3}$,
denoted by $\mathcal A^\dagger$, is the unique tensor
satisfying the following Penrose equations:
\begin{equation*}
\mathcal A*\mathcal A^\dagger*\mathcal A
=\mathcal A,
\mathcal A^\dagger*\mathcal A*\mathcal A^\dagger
=\mathcal A^\dagger,
(\mathcal A*\mathcal A^\dagger)^T
=\mathcal A*\mathcal A^\dagger,
(\mathcal A^\dagger*\mathcal A)^T
=\mathcal A^\dagger*\mathcal A.
\label{eq:penrose}
\end{equation*}
    
\end{definition}


Among all solutions of \eqref{eq:t-product-linear-system}, the
unique solution with the minimum Frobenius norm is
given by
\begin{equation*}
\mathcal X^\dagger
=
\mathcal A^\dagger*\mathcal B.
\label{eq:minimum-norm-solution}
\end{equation*}

Furthermore, the minimum-norm solution belongs to the
range of the adjoint tensor operator. In terms of the
block-circulant representation, this property can be
expressed as
\begin{equation*}
\operatorname{unfold}(\mathcal X^\dagger)
\in
\operatorname{Range}
\left(\operatorname{bcirc}(\mathcal A)^T\right).
\label{eq:minimum-norm-range}
\end{equation*}

For any index set
$\mathcal I\subseteq\{1,\ldots,m\}$,
we define the row-selection operator
$\mathcal P_{\mathcal I}$ by
\begin{equation*}
(\mathcal P_{\mathcal I}\mathcal R)_{i,:,:}
=
\begin{cases}
\mathcal R_{i,:,:},&i\in\mathcal I,\\
\mathcal O,&i\notin\mathcal I,
\end{cases}
\label{eq:row-selection-operator}
\end{equation*}
where $\mathcal O$ denotes the zero tensor of
appropriate dimensions.

\section{Greedy residual tensor Kaczmarz methods}\label{S3}
Considering the separability of the $t$-product in the first
tensor mode, the idea of Kaczmarz methods can be naturally
extended to solve the consistent tensor linear system \eqref{eq:t-product-linear-system}
by seeking an approximate solution that minimizes
$\|\mathcal X-\mathcal X_k\|_F$ subject to
\begin{equation*}
    \mathcal A_{i_k,:,:}*\mathcal X
    =\mathcal B_{i_k,:,:},
    \label{eq:row_constraint}
\end{equation*}
where $i_k$ denotes the selected row index.

For example, by randomly selecting the row index $i_k$ with $p(i) = \frac{\|\mathcal{A}_{i,:,:}\|_F}{\|\mathcal{A}\|_F} \quad (i=1,2,\dots,m)
$, the tensor Kaczmarz iteration can be expressed as
\begin{equation*}
    \mathcal X_{k+1}
    =
    \mathcal X_k-
    \mathcal A_{i_k,:,:}^{\dagger}*
    \left(
    \mathcal A_{i_k,:,:}*\mathcal X_k
    -\mathcal B_{i_k,:,:}
    \right),
    \label{eq:randomized_tensor_kaczmarz}
\end{equation*}
or equivalently,
\begin{equation*}
    \mathcal X_{k+1}
    =\mathcal X_k
    -\mathcal A_{i_k,:,:}^{T}*
    \left(
    \mathcal A_{i_k,:,:}*
    \mathcal A_{i_k,:,:}^{T}
    \right)^\dagger*\left(
    \mathcal A_{i_k,:,:}*\mathcal X_k
    -\mathcal B_{i_k,:,:}
    \right).
\label{eq:row_projection}
\end{equation*}
This iteration is the randomized tensor
Kaczmarz method \cite{MaMolitor2022}.

Moreover, by choosing the row index according to the
maximum residual criterion
\begin{equation*}
    i_k\in
    \underset{1\leq i\leq m}{\operatorname{arg\,max}}
    \left\|
    \mathcal A_{i,:,:}*\mathcal X_k
    -\mathcal B_{i,:,:}
    \right\|_F,
    \label{eq:maximum_residual}
\end{equation*}
a randomized tensor Kaczmarz-Motzkin method can be obtained \cite{DeLoera2017}.

Given a tensor
$\mathcal W_k\in\mathbb R^{m\times p\times n_3}$,
we first consider an iterative scheme of the form
\begin{equation}
    \mathcal X_{k+1}
    =
    \mathcal X_k+
    \lambda_k\mathcal A^T*\mathcal W_k,
    \label{eq:general_iteration}
\end{equation}
where $\lambda_k$ is a scalar step length.

The next iterate is required to satisfy the following
scalar condition:
\begin{equation}
    \left\langle
    \mathcal W_k,\mathcal A*\mathcal X_{k+1}
    \right\rangle
    =
    \left\langle
    \mathcal W_k,\mathcal B
    \right\rangle.
    \label{eq:general_condition}
\end{equation}
Substituting \eqref{eq:general_iteration} into
\eqref{eq:general_condition}, we obtain
\begin{equation*}
    \left\langle
    \mathcal W_k,\mathcal A*\mathcal X_k
    \right\rangle+
    \lambda_k
    \left\langle
    \mathcal W_k,
    \mathcal A*\mathcal A^T*\mathcal W_k
    \right\rangle
    =
    \left\langle
    \mathcal W_k,\mathcal B
    \right\rangle.
\end{equation*}
By the adjoint identity of the $t$-product, it follows that
\begin{equation*}
    \lambda_k
    =
    \frac{
    \left\langle
    \mathcal W_k,\mathcal B-\mathcal A*\mathcal X_k
    \right\rangle
    }{
    \left\langle
    \mathcal A^T*\mathcal W_k,
    \mathcal A^T*\mathcal W_k
    \right\rangle
    }.
\end{equation*}
Therefore, the general step length is given by
\begin{equation}
    \lambda_k
    =
    \frac{
    \langle\mathcal W_k,\mathcal R_k\rangle
    }{
    \|\mathcal A^T*\mathcal W_k\|_F^2
    },
    \label{eq:general_stepsize}
\end{equation}
where
\begin{equation*}
    \mathcal R_k
    =
    \mathcal B-\mathcal A*\mathcal X_k
    \label{eq:full_residual}
\end{equation*}
is the residual tensor.

It is clear from \eqref{eq:general_stepsize} that
different choices of $\mathcal W_k$ lead to different
tensor Kaczmarz iterations. Instead of using the entire
residual tensor as the weight, we introduce an adaptive greedy residual selection strategy based on the row-wise residual energies that incorporates information
from multiple equations through a composite correction direction, without computing the Moore--Penrose inverse of a selected block tensor.

Specifically, for each row index
$i=1,2,\ldots,m$, define
\begin{equation*}
    r_{k,i}
    =
    \|(\mathcal R_k)_{i,:,:}\|_F^2.
   \label{eq:rowenergy}
\end{equation*}
Instead of prescribing a fixed selection parameter, we determine
the number of selected rows adaptively. Let
$r_{k,(1)}\geq r_{k,(2)}\geq\cdots\geq r_{k,(m)}$ denote the
row-wise residual energies in nonincreasing order, with ties
resolved by preferring the smaller row index. For $1\leq q\leq m$,
define the cumulative residual energy
\begin{equation}
    S_k(q)=\sum_{j=1}^{q}r_{k,(j)},
    \qquad S_k(m)=\|\mathcal R_k\|_F^2.
    \label{eq:grtk-prefix-energy}
\end{equation}
The ordering is introduced only to define the cumulative energy;
it need not be computed by a full sort.

The number of selected rows affects both the captured residual
energy and the computational cost of the correction. We use
$m+q$ as a normalized cost proxy, in which the term $m$ represents
the work associated with evaluating all row residual energies and
the term $q$ represents the additional row-dependent work of
forming the correction. To balance the captured residual energy and the estimated
computational cost, we choose
\begin{equation}
    q_k=\min\mathop{\operatorname{arg\,max}}\limits_{1\leq q\leq m}
    \frac{S_k(q)}{m+q}.
    \label{eq:grtk-adaptive-q}
\end{equation}
Here $q$ denotes a candidate integer block size, whereas $q_k$
denotes the number of rows selected at iteration $k$.
If multiple values of $q$ maximize the objective function, the smallest one is selected.

Given the adaptive selection parameter $q_k$ satisfying
$1\leq q_k\leq m$, we select the $q_k$ indices associated
with the largest row-wise residual energies, namely,
\begin{equation}
    \mathcal I_k\in
    \underset{
    \substack{
    \mathcal I\subseteq\{1,\ldots,m\}\\
    |\mathcal I|=q_k
    }}
    {\operatorname{arg\,max}}
    \sum_{i\in\mathcal I}r_{k,i}.
    \label{eq:topq_index}
\end{equation}
For equal residual energies, smaller row indices are preferred.

Let $\mathcal P_{\mathcal I_k}$ denote the row-selection
operator associated with $\mathcal I_k$. The selected
residual tensor is defined as
\begin{equation}
    \mathcal R_k^{(q_k)}
    =
    \mathcal P_{\mathcal I_k}\mathcal R_k,
    \label{eq:topq_residual}
\end{equation}
where the selected row slices are retained and all
remaining row slices are set to zero.
Consequently,
\begin{equation*}
\|\mathcal R_k^{(q_k)}\|_F^2
=
\sum_{i\in\mathcal I_k}r_{k,i},
\qquad
\|\mathcal R_k\|_F^2
=
\sum_{i=1}^{m}r_{k,i}.
\label{eq:residual-energy-decomposition}
\end{equation*}

We then adaptively choose the residual tensor as the
weight in \eqref{eq:general_iteration}, that is,
\begin{equation}
    \mathcal W_k=\mathcal R_k^{(q_k)}.
    \label{eq:topq_weight}
\end{equation}
By the construction of $\mathcal R_k^{(q_k)}$, we have
\begin{equation}
    \left\langle
    \mathcal R_k^{(q_k)},\mathcal R_k
    \right\rangle
    =
    \|\mathcal R_k^{(q_k)}\|_F^2.
    \label{eq:topq_inner}
\end{equation}
Substituting \eqref{eq:topq_weight} into
\eqref{eq:general_stepsize} gives
\begin{equation}
    \lambda_k
    =
    \frac{
    \|\mathcal R_k^{(q_k)}\|_F^2
    }{
    \|\mathcal A^T*\mathcal R_k^{(q_k)}\|_F^2
    }.
    \label{eq:topq_stepsize}
\end{equation}

\begin{algorithm}[htbp]
\caption{Greedy residual tensor Kaczmarz method (GRTK)}
\label{alg:topq}
\begin{algorithmic}[1]
\Require $\mathcal{A} \in \mathbb{R}^{m\times\ell\times n_3}$, $\mathcal{B} \in \mathbb{R}^{m \times p \times n_3}$,
initial tensor $\mathcal X_0 \in \mathbb{R}^{\ell\times p\times n_3}$
\Ensure Approximate solution $\mathcal X_k$
\For{$k=0,1,2,\ldots$}
    \State $\mathcal R_k
    \gets\mathcal B-\mathcal A*\mathcal X_k$
    \State Compute
    $r_{k,i}=\|(\mathcal R_k)_{i,:,:}\|_F^2$,
    $i=1,\ldots,m$
    \State Construct a min-heap $\mathcal H$ of all $m$ row
    residual energies, discarding the larger row index first in a tie
    \State $q\gets m$, $s\gets\sum_{i=1}^m r_{k,i}$
    \State Let $e_{\min}$ denote the current root energy of $\mathcal H$
    \While{$q>1$ and $(m+q)e_{\min}\leq s$}
        \State $s\gets s-e_{\min}$
        \State Delete the heap root and restore the heap
        \State $q\gets q-1$; update $e_{\min}$ to the new root energy
    \EndWhile
    \State $q_k\gets q$; set $\mathcal I_k$ to the row indices stored in $\mathcal H$
    \State $\mathcal R_k^{(q_k)}
    \gets\mathcal P_{\mathcal I_k}\mathcal R_k$
    \State $\mathcal G_k
    \gets\mathcal A^T*\mathcal R_k^{(q_k)}$
    \If{$\|\mathcal G_k\|_F=0$}
        \State \textbf{break}
    \EndIf
    \State $\alpha_k
    \gets\|\mathcal R_k^{(q_k)}\|_F^2/
    \|\mathcal G_k\|_F^2$
    \State $\mathcal X_{k+1}
    \gets\mathcal X_k+\alpha_k\mathcal G_k$
    \If{the stopping criterion is satisfied}
        \State \textbf{break}
    \EndIf
\EndFor
\end{algorithmic}
\end{algorithm}

Consequently, the proposed greedy residual tensor Kaczmarz
iteration is given by
\begin{equation}
    \mathcal X_{k+1}
    =
    \mathcal X_k+
    \frac{
    \|\mathcal R_k^{(q_k)}\|_F^2
    }{
    \|\mathcal A^T*\mathcal R_k^{(q_k)}\|_F^2
    }
    \mathcal A^T*\mathcal R_k^{(q_k)}.
    \label{eq:topq_update}
\end{equation}

The corresponding greedy residual tensor Kaczmarz method is summarized in detail in Algorithm ~\ref{alg:topq}.

The selected index set in \eqref{eq:topq_index} can be
identified efficiently by an adaptive min-heap. To determine
$q_k$, we construct an initial min-heap containing all $m$ row
energies and their indices. At a heap of size $q$, let its minimum
energy be $e_{\min}=r_{k,(q)}$ and let the sum of the retained
energies be $S_k(q)$. Whenever the deletion of this minimum
energy does not decrease the objective function in
\eqref{eq:grtk-adaptive-q}, the root is deleted and the heap
property is restored. In the case of equal energies, the
larger row index is deleted first. The following proposition
shows that the procedure determines the global maximizer of
the adaptive selection criterion.

\begin{proposition}
\label{prop:grtk-adaptive-heap}
Let $F_k(q)=S_k(q)/(m+q)$. The adaptive min-heap procedure
in Algorithm~\ref{alg:topq} yields the smallest maximizer
$q_k$ in \eqref{eq:grtk-adaptive-q} and identifies the indices
corresponding to the $q_k$ largest row residual energies.
\end{proposition}

\begin{proof}
For $2\leq q\leq m$, since
$S_k(q-1)=S_k(q)-r_{k,(q)}$, we have
\begin{equation}
 F_k(q-1)\geq F_k(q)
 \quad\Longleftrightarrow\quad
 (m+q)r_{k,(q)}\leq S_k(q).
 \label{eq:grtk-deletion-criterion}
\end{equation}
Thus, the heap root is deleted precisely when the objective
does not decrease.

To show that the resulting maximizer is global, define, for
$1\leq j<m$,
\begin{equation*}
 d_j=(m+j)r_{k,(j+1)}-S_k(j).
\end{equation*}
Then
\begin{equation*}
 F_k(j+1)-F_k(j)
 =\frac{d_j}{(m+j)(m+j+1)}.
\end{equation*}
Moreover, for $1\leq j<m-1$, we have
\begin{equation*}
 \begin{aligned}
 d_{j+1}-d_j
 &=(m+j+1)\big(r_{k,(j+2)}-r_{k,(j+1)}\big)\\
 &\leq 0.
 \end{aligned}
\end{equation*}
Consequently, the signs of the successive differences of
$F_k$ can change only from nonnegative to nonpositive.
Starting from $q=m$ and decreasing $q$ whenever
\eqref{eq:grtk-deletion-criterion} holds therefore reaches the
smallest global maximizer. If $m=1$, the assertion is immediate.
Since deleting the smallest retained energy preserves the set
of largest energies, the retained indices are precisely those
in \eqref{eq:topq_index}, with smaller row indices preferred
in the case of equal residual energies.
\end{proof}

Thus, the exact $q_k$ largest row-wise residual energies can
be identified without completely sorting all $m$ energies.
The construction of the initial heap requires $O(m)$ operations,
and the subsequent $m-q_k$ root deletions require
$O((m-q_k)\log m)$ operations. Hence, the selection requires
$O(m+(m-q_k)\log m)$ operations and $O(m)$ additional storage,
including the storage for the row indices.

The following energy estimate is a direct consequence
of the adaptive greedy residual selection rule and plays an important
role in the convergence analysis.

\begin{lemma}
\label{lem:topq_energy}
For the selected residual tensor defined in
\eqref{eq:topq_residual}, it holds that
\begin{equation*}
    \|\mathcal R_k^{(q_k)}\|_F^2
    \geq
    \frac{q_k}{m}\|\mathcal R_k\|_F^2.
\end{equation*}
Furthermore, the cost-adaptive selection rule
\eqref{eq:grtk-adaptive-q} implies
\begin{equation}
    \|\mathcal R_k^{(q_k)}\|_F^2
    \geq
    \frac{m+q_k}{2m}\|\mathcal R_k\|_F^2
    \geq
    \frac{m+1}{2m}\|\mathcal R_k\|_F^2.
    \label{eq:topq_energy_bound}
\end{equation}
\end{lemma}

\begin{proof}
The selected set $\mathcal I_k$ contains the indices
corresponding to the $q_k$ largest elements of the
nonnegative sequence
$\{r_{k,i}\}_{i=1}^{m}$. Hence, the average of the
selected $q_k$ elements is no smaller than the average
of all $m$ elements. Consequently,
\begin{equation*}
\begin{aligned}
    \|\mathcal R_k^{(q_k)}\|_F^2
    =
    \sum_{i\in\mathcal I_k}r_{k,i} \geq
    \frac{q_k}{m}\sum_{i=1}^{m}r_{k,i}=
    \frac{q_k}{m}\|\mathcal R_k\|_F^2,
\end{aligned}
\end{equation*}
which establishes the first estimate.

By the optimality of $q_k$ in \eqref{eq:grtk-adaptive-q},
taking $q=m$ for comparison gives
\begin{equation*}
 \frac{S_k(q_k)}{m+q_k}\geq\frac{S_k(m)}{2m}.
\end{equation*}
It follows from \eqref{eq:grtk-prefix-energy} and the
definition of the selected residual tensor that
\begin{equation*}
 \|\mathcal R_k^{(q_k)}\|_F^2
 =S_k(q_k)
 \geq\frac{m+q_k}{2m}S_k(m)
 =\frac{m+q_k}{2m}\|\mathcal R_k\|_F^2.
\end{equation*}
The second inequality in \eqref{eq:topq_energy_bound} follows
from $q_k\geq1$, which completes the proof.
\end{proof}

Before presenting the convergence analysis, we verify
that the denominator in \eqref{eq:topq_stepsize} is
nonzero whenever the current iterate is not an exact
solution.

Let $\mathcal X^\dagger$ denote the minimum-Frobenius-norm
solution of \eqref{eq:t-product-linear-system}. Since the system is
consistent, we have
\begin{equation*}
    \mathcal R_k
    =
    \mathcal B-\mathcal A*\mathcal X_k
    =
    \mathcal A*(\mathcal X^\dagger-\mathcal X_k).
\end{equation*}
Using \eqref{eq:topq_inner} and the adjoint identity,
we obtain
\begin{equation}
\begin{aligned}
    \|\mathcal R_k^{(q_k)}\|_F^2
    =
    \left\langle
    \mathcal R_k^{(q_k)},\mathcal R_k
    \right\rangle=
    \left\langle
    \mathcal A^T*\mathcal R_k^{(q_k)},
    \mathcal X^\dagger-\mathcal X_k
    \right\rangle.
\end{aligned}
\label{eq:denominator_identity}
\end{equation}
Therefore, if
$\mathcal A^T*\mathcal R_k^{(q_k)}=\mathcal O$,
then \eqref{eq:denominator_identity} implies
$\mathcal R_k^{(q_k)}=\mathcal O$.
Since $q_k\geq1$ and $\mathcal I_k$ contains the indices
with the largest residual energies, this further implies
$\mathcal R_k=\mathcal O$. In this case, $\mathcal X_k$
is already an exact solution, and the iteration is
terminated. Thus, the denominator in
\eqref{eq:topq_stepsize} is positive at every
nonterminal iteration.

Next, the convergence of the proposed
greedy residual tensor Kaczmarz method is investigated.

For a tensor $\mathcal A$, define its range space by
\begin{equation*}
    \mathcal R(\mathcal A^T)
    :=
    \left\{
    \mathcal A^T*\mathcal Y:
    \mathcal Y\in\mathbb R^{m\times p\times n_3}
    \right\}.
\end{equation*}
For the initial value
$\mathcal X_0\in\mathcal R(\mathcal A^T)$,
all iterates generated by \eqref{eq:topq_update}
remain in $\mathcal R(\mathcal A^T)$.
Indeed, since
$\mathcal A^T*\mathcal R_k^{(q_k)}
\in\mathcal R(\mathcal A^T)$
and $\mathcal R(\mathcal A^T)$ is a linear space,
the update
\[
    \mathcal X_{k+1}
    =
    \mathcal X_k+
    \alpha_k\mathcal A^T*\mathcal R_k^{(q_k)}
\]
belongs to $\mathcal R(\mathcal A^T)$ whenever
$\mathcal X_k$ does. The assertion follows by induction.
Moreover, the minimum-Frobenius-norm solution
$\mathcal X^\dagger$ is the unique solution of
\eqref{eq:t-product-linear-system} in this range space.

Let
\begin{equation*}
    M=\operatorname{bcirc}(\mathcal A).
\end{equation*}
Assume that $\operatorname{rank}(M)>0$, and denote
the largest singular value and the smallest positive
singular value of $M$ by
$\sigma_{\max}(M)$ and $\sigma_{\min}^{+}(M)$,
respectively.

For every tensor $\mathcal E$ satisfying
$\operatorname{unfold}(\mathcal E)\in
\operatorname{Range}(M^T)$, the singular-value
bounds give
\begin{equation}
    \sigma_{\min}^{+}(M)\|\mathcal E\|_F
    \leq
    \|\mathcal A*\mathcal E\|_F
    \leq
    \sigma_{\max}(M)\|\mathcal E\|_F.
    \label{eq:range_singular_bound}
\end{equation}

We first establish the following decrease property.

\begin{lemma}
\label{lem:topq_descent}
Let $\mathcal X^\dagger$ be the minimum-Frobenius-norm
solution of \eqref{eq:t-product-linear-system}. At every
nonterminal iteration of \eqref{eq:topq_update}, it holds that
\begin{equation}
    \|\mathcal X_{k+1}-\mathcal X^\dagger\|_F^2
    =
    \|\mathcal X_k-\mathcal X^\dagger\|_F^2-
    \frac{\|\mathcal R_k^{(q_k)}\|_F^4}
    {\|\mathcal A^T*\mathcal R_k^{(q_k)}\|_F^2}.
\label{eq:topq_descent}
\end{equation}
\end{lemma}

\begin{proof}
Let
\[
    \mathcal E_k=\mathcal X_k-\mathcal X^\dagger,
    \qquad
    \mathcal G_k=\mathcal A^T*\mathcal R_k^{(q_k)}.
\]
Since
$\mathcal R_k=-\mathcal A*\mathcal E_k$,
the adjoint identity and \eqref{eq:topq_inner} yield
\begin{equation*}
    \left\langle\mathcal E_k,\mathcal G_k\right\rangle
    =
    \left\langle
    \mathcal A*\mathcal E_k,
    \mathcal R_k^{(q_k)}
    \right\rangle=
    -\left\langle
    \mathcal R_k,\mathcal R_k^{(q_k)}
    \right\rangle=
    -\|\mathcal R_k^{(q_k)}\|_F^2.
\end{equation*}
Using
$\mathcal X_{k+1}-\mathcal X^\dagger
=\mathcal E_k+\alpha_k\mathcal G_k$,
we obtain
\begin{equation*}
\begin{aligned}
    \|\mathcal E_{k+1}\|_F^2
    &=
    \|\mathcal E_k\|_F^2
    +2\alpha_k
    \left\langle\mathcal E_k,\mathcal G_k\right\rangle
    +\alpha_k^2\|\mathcal G_k\|_F^2\\
    &=
    \|\mathcal E_k\|_F^2
    -2\alpha_k\|\mathcal R_k^{(q_k)}\|_F^2
    +\alpha_k^2\|\mathcal G_k\|_F^2.
\end{aligned}
\end{equation*}
Substituting
\[
    \alpha_k=
    \frac{\|\mathcal R_k^{(q_k)}\|_F^2}
    {\|\mathcal G_k\|_F^2}
\]
into the above equality proves
\eqref{eq:topq_descent}.
\end{proof}

We are now ready to establish the linear convergence
of the proposed method.

\begin{theorem}
\label{thm:topq_convergence}
Suppose that the tensor system
\eqref{eq:t-product-linear-system} is consistent,
$\operatorname{rank}(M)>0$, and
$\mathcal X_0\in\mathcal R(\mathcal A^T)$.
Let $\mathcal X_k$ be generated by
Algorithm~\ref{alg:topq}, where $q_k$ is selected by \eqref{eq:grtk-adaptive-q}.
Then, the proposed method converges to the
minimum-Frobenius-norm solution
$\mathcal X^\dagger$ and satisfies
\begin{equation*}
    \|\mathcal X_{k+1}-\mathcal X^\dagger\|_F^2
    \leq
    (1-\vartheta_k)
    \|\mathcal X_k-\mathcal X^\dagger\|_F^2,
    \label{eq:topq_linear_one_step}
\end{equation*}
where
\begin{equation*}
    \vartheta_k
    =
    \frac{m+q_k}{2m}
    \frac{\sigma_{\min}^{+}(M)^2}
    {\sigma_{\max}(M)^2}.
    \label{eq:topq_contraction_factor}
\end{equation*}
Consequently, defining
\begin{equation}
    \vartheta_*=
    \frac{m+1}{2m}
    \frac{\sigma_{\min}^{+}(M)^2}{\sigma_{\max}(M)^2}
    \leq\vartheta_k,
    \label{eq:grtk-uniform-contraction}
\end{equation}
we have
\begin{equation}
 \begin{aligned}
    \|\mathcal X_k-\mathcal X^\dagger\|_F^2
    &\leq
    \prod_{j=0}^{k-1}(1-\vartheta_j)
    \|\mathcal X_0-\mathcal X^\dagger\|_F^2\\
    &\leq
    (1-\vartheta_*)^k
    \|\mathcal X_0-\mathcal X^\dagger\|_F^2.
 \end{aligned}
 \label{eq:topq_global_bound}
\end{equation}
If $\vartheta_k=1$, the method reaches the exact solution
at iteration $k+1$. If a solution is reached in finitely
many steps, subsequent iterates may be taken equal to that
solution.
\end{theorem}

\begin{proof}
Let
\begin{equation*}
    \mathcal E_k=\mathcal X_k-\mathcal X^\dagger.
\end{equation*}
Since $\mathcal X^\dagger$ is the minimum-Frobenius-norm
solution of the consistent tensor system, it belongs to
$\mathcal R(\mathcal A^T)$.
Moreover, the initial condition
$\mathcal X_0\in\mathcal R(\mathcal A^T)$ and the
iteration formula of Algorithm~\ref{alg:topq} imply
that all subsequent iterates remain in
$\mathcal R(\mathcal A^T)$, since
$\mathcal A^T*\mathcal R_k^{(q_k)}
\in\mathcal R(\mathcal A^T)$.
Consequently,
\begin{equation*}
    \mathcal E_k\in\mathcal R(\mathcal A^T),
    \qquad k\geq0.
\end{equation*}

By the adjoint identity of the $t$-product, we have
\begin{equation*}
\begin{aligned}
    \langle\mathcal E_k,
    \mathcal A^T*\mathcal R_k^{(q_k)}\rangle
    =
    \langle\mathcal A*\mathcal E_k,
    \mathcal R_k^{(q_k)}\rangle=
    -\|\mathcal R_k^{(q_k)}\|_F^2.
\end{aligned}
\end{equation*}
Thus, if
$\mathcal A^T*\mathcal R_k^{(q_k)}=\mathcal O$,
then $\mathcal R_k^{(q_k)}=\mathcal O$.
Since the selected $q_k$ row residuals have the largest
row-wise residual energies and $q_k\geq1$, this implies
$\mathcal R_k=\mathcal O$.
Hence, $\mathcal X_k$ is already a solution of the
consistent tensor system. Since it also belongs to
$\mathcal R(\mathcal A^T)$, it must coincide with
$\mathcal X^\dagger$.

Therefore, it suffices to consider the nonterminal case
$\mathcal A^T*\mathcal R_k^{(q_k)}\neq\mathcal O$.

By Lemma~\ref{lem:topq_descent}, we have
\begin{equation*}
\begin{aligned}
    \|\mathcal E_{k+1}\|_F^2
    &=
    \|\mathcal E_k\|_F^2
    -
    \frac{\|\mathcal R_k^{(q_k)}\|_F^4}
    {\|\mathcal A^T*\mathcal R_k^{(q_k)}\|_F^2}.
\end{aligned}
\end{equation*}
Using the spectral norm inequality, it follows that
\begin{equation*}
    \|\mathcal A^T*\mathcal R_k^{(q_k)}\|_F^2
    \leq
    \sigma_{\max}(M)^2
    \|\mathcal R_k^{(q_k)}\|_F^2.
\end{equation*}
Therefore,
\begin{equation*}
\begin{aligned}
    \|\mathcal E_{k+1}\|_F^2
    &\leq
    \|\mathcal E_k\|_F^2
    -
    \frac{1}{\sigma_{\max}(M)^2}
    \|\mathcal R_k^{(q_k)}\|_F^2.
\end{aligned}
\end{equation*}
By Lemma~\ref{lem:topq_energy}, we further obtain
\begin{equation*}
\begin{aligned}
    \|\mathcal E_{k+1}\|_F^2
    &\leq
    \|\mathcal E_k\|_F^2
    -
    \frac{m+q_k}{2m\sigma_{\max}(M)^2}
    \|\mathcal R_k\|_F^2.
\end{aligned}
\end{equation*}
Since
$\mathcal R_k=-\mathcal A*\mathcal E_k$
and $\mathcal E_k\in\mathcal R(\mathcal A^T)$,
the lower singular-value bound
\eqref{eq:range_singular_bound} gives
\begin{equation*}
    \|\mathcal R_k\|_F^2
    \geq
    \sigma_{\min}^{+}(M)^2
    \|\mathcal E_k\|_F^2.
\end{equation*}
Combining the above inequalities, it is obtained that
\begin{equation*}
\begin{aligned}
    \|\mathcal E_{k+1}\|_F^2
    \leq
    \left(
    1-
    \frac{m+q_k}{2m}
    \frac{\sigma_{\min}^{+}(M)^2}
    {\sigma_{\max}(M)^2}
    \right)
    \|\mathcal E_k\|_F^2=
    (1-\vartheta_k)\|\mathcal E_k\|_F^2.
\end{aligned}
\end{equation*}
Since $q_k\geq1$, we have $\vartheta_k\geq\vartheta_*>0$.
Applying the one-step estimate recursively establishes
\eqref{eq:topq_global_bound} and completes the proof.
\end{proof}


\begin{proposition}
\label{prop:grtk-cost-bound}
At a nonterminal iterate $\mathcal X_k$, let
$\mathcal R_k^{(q)}$ denote the residual tensor obtained by
retaining the $q$ largest row-wise residual energies,
for any integer $1\leq q\leq m$. Define
\begin{equation}
 D_k(q)=
 \frac{S_k(q)^2}{\|\mathcal A^T*\mathcal R_k^{(q)}\|_F^2}.
 \label{eq:grtk-candidate-decrease}
\end{equation}
Under the assumptions of Theorem~\ref{thm:topq_convergence},
$D_k(q)$ is the exact decrease of the squared solution error
for the basic correction based on these $q$ rows. The adaptive
selection \eqref{eq:grtk-adaptive-q} maximizes the following
lower bound on the error decrease per unit estimated cost:
\begin{equation}
 \frac{D_k(q)}{m+q}
 \geq
 \frac{S_k(q)}{(m+q)\sigma_{\max}(M)^2}.
 \label{eq:grtk-cost-normalized}
\end{equation}
Moreover, let $C_K=\sum_{k=0}^{K-1}(m+q_k)$ denote the cumulative
estimated cost of the first $K$ iterations of GRTK. Then
\begin{equation*}
 \|\mathcal X_K-\mathcal X^\dagger\|_F^2
 \leq
 \exp\left(-\frac{C_K}{2m}
 \frac{\sigma_{\min}^{+}(M)^2}{\sigma_{\max}(M)^2}\right)
 \|\mathcal X_0-\mathcal X^\dagger\|_F^2.
 \label{eq:grtk-cumulative-cost}
\end{equation*}
\end{proposition}

\begin{proof}
For any nonterminal iterate and any $q\geq1$, the selected
residual has positive energy, and the denominator in
\eqref{eq:grtk-candidate-decrease} is positive by the same
argument as for \eqref{eq:topq_stepsize}.
Lemma~\ref{lem:topq_descent} applies to the basic correction
for any such selected residual and gives the decrease $D_k(q)$.
Since
\begin{equation*}
 \|\mathcal A^T*\mathcal R_k^{(q)}\|_F^2
 \leq\sigma_{\max}(M)^2 S_k(q),
\end{equation*}
it follows that $D_k(q)\geq S_k(q)/\sigma_{\max}(M)^2$.
Dividing by $m+q$ gives \eqref{eq:grtk-cost-normalized},
whose right-hand side is maximized by \eqref{eq:grtk-adaptive-q}.

Furthermore, by Theorem~\ref{thm:topq_convergence}
and the inequality $1-x\leq\exp(-x)$, we obtain
\begin{equation*}
 \begin{aligned}
 \|\mathcal X_K-\mathcal X^\dagger\|_F^2
 &\leq\prod_{k=0}^{K-1}(1-\vartheta_k)
       \|\mathcal X_0-\mathcal X^\dagger\|_F^2\\
 &\leq\exp\left(-\sum_{k=0}^{K-1}\vartheta_k\right)
       \|\mathcal X_0-\mathcal X^\dagger\|_F^2\\
 &=\exp\left(-\frac{C_K}{2m}
       \frac{\sigma_{\min}^{+}(M)^2}{\sigma_{\max}(M)^2}\right)
       \|\mathcal X_0-\mathcal X^\dagger\|_F^2.
 \end{aligned}
\end{equation*}
This completes the proof.
\end{proof}



To further exploit the information contained in consecutive
iterates, we incorporate a heavy-ball momentum term into the
basic GRTK iteration inspired by the heavy ball momentum acceleration proposed by \cite{Polyak1964}. Let
\begin{equation*}
 \mathcal S_{k-1}
 =
 \mathcal X_k-\mathcal X_{k-1}
 \label{eq:hb-displacement}
\end{equation*}
denote the displacement between two consecutive iterates.
The resulting accelerated iteration is defined by
\begin{equation}
 \mathcal X_{k+1}
 =
 \mathcal X_k+\alpha_k\mathcal G_k
 +\gamma_k\mathcal S_{k-1},
 \label{eq:hb-iteration}
\end{equation}
where $\mathcal G_k$ and $\alpha_k$ are the composite
correction direction and the step length, respectively,
as defined in the Algorithm ~\ref{alg:topq}, and $\gamma_k$
is an adaptive momentum parameter.

To determine a suitable momentum parameter, we consider
minimizing the squared Frobenius distance between the next
iterate and the minimum-Frobenius-norm solution
$\mathcal X^\dagger$ along the preceding displacement
direction. Specifically, consider
\begin{equation*}
 \min_{\gamma\in\mathbb R}
 \Phi_k(\gamma)
 =
 \frac{1}{2}
 \left\|
 \mathcal X_k+\alpha_k\mathcal G_k
 +\gamma\mathcal S_{k-1}
 -\mathcal X^\dagger
 \right\|_F^2.
 \label{eq:hb-objective}
\end{equation*}
If $\mathcal S_{k-1}\neq\mathcal O$, differentiating
$\Phi_k(\gamma)$ with respect to $\gamma$ gives
\begin{equation*}
\begin{aligned}
 \Phi_k'(\gamma)
 =
 \left\langle
 \mathcal X_k-\mathcal X^\dagger
 +\alpha_k\mathcal G_k
 +\gamma\mathcal S_{k-1},
 \mathcal S_{k-1}
 \right\rangle.
\end{aligned}
\end{equation*}
Setting $\Phi_k'(\gamma)=0$, we obtain the unique minimizer
\begin{equation}
 \gamma_k^{\mathrm{opt}}
 =
 -\frac{
 \left\langle
 \mathcal X_k-\mathcal X^\dagger
 +\alpha_k\mathcal G_k,
 \mathcal S_{k-1}
 \right\rangle
 }{
 \|\mathcal S_{k-1}\|_F^2
 }.
 \label{eq:hb-optimal-gamma}
\end{equation}
Since
\begin{equation*}
 \Phi_k''(\gamma)
 =
 \|\mathcal S_{k-1}\|_F^2>0,
\end{equation*}
the minimizer is unique.

However, the exact solution $\mathcal X^\dagger$ is
generally unavailable. Therefore, the minimizer in
\eqref{eq:hb-optimal-gamma} cannot be evaluated directly.
By omitting the term involving the unknown error
$\mathcal X_k-\mathcal X^\dagger$, we adopt the following
computable adaptive momentum parameter:
\begin{equation*}
 \gamma_k
 =
 -\alpha_k
 \frac{
 \left\langle
 \mathcal G_k,\mathcal S_{k-1}
 \right\rangle
 }{
 \|\mathcal S_{k-1}\|_F^2
 },
 \qquad
 \mathcal S_{k-1}\neq\mathcal O.
 \label{eq:hb-gamma}
\end{equation*}
For the first iteration, we set
$\mathcal X_{-1}=\mathcal X_0$, so that
$\mathcal S_{-1}=\mathcal O$ and $\gamma_0=0$.
More generally, we set $\gamma_k=0$ whenever
$\mathcal S_{k-1}=\mathcal O$.

For the computable momentum parameter, the actual correction
satisfies
\begin{equation*}
 \left\langle\alpha_k\mathcal G_k+
 \gamma_k\mathcal S_{k-1},\mathcal S_{k-1}\right\rangle=0.
 \label{eq:grtk-hb-orthogonality}
\end{equation*}
Indeed, this follows directly from the expression for
$\gamma_k$ when $\mathcal S_{k-1}\neq\mathcal O$, and is
trivial otherwise. Equivalently, for a nonzero preceding
displacement, $\gamma_k$ minimizes the squared norm of
$\alpha_k\mathcal G_k+\gamma\mathcal S_{k-1}$ over
 $\gamma\in\mathbb R$. 

The sign of $\gamma_k$ is determined by the inner product
between the current composite correction direction and
the preceding displacement. The resulting method
is referred to as GRTK-HB in Algorithm \ref{alg:topkhb}.

\begin{algorithm}[htbp]
\caption{Greedy residual tensor Kaczmarz method with adaptive heavy-ball momentum (GRTK-HB)}
\label{alg:topkhb}
\begin{algorithmic}[1]
\Require $\mathcal{A} \in \mathbb{R}^{m\times\ell\times n_3}$, $\mathcal{B} \in \mathbb{R}^{m \times p \times n_3}$, initial tensors $\X_{-1}=\X_0$ with
$\operatorname{unfold}(\X_0)\in\operatorname{Range}(\bcirc(\A)^T)$
\Ensure Approximate solution $\X_k$
\For{$k=0,1,2,\ldots$}
  \State $\R_k\gets\B-\A*\X_k$
  \State Compute $r_{k,i}=\|(\R_k)_{i,:,:}\|_F^2$ for $i=1,\ldots,m$
  \State Determine $q_k$ and $\I_k$ by the adaptive min-heap
  selection in Algorithm~\ref{alg:topq}
  \State $\R_k^{(q_k)}\gets\mathcal P_{\I_k}\R_k$
  \State $\G_k\gets\A^T*\R_k^{(q_k)}$
  \If{$\norm{\G_k}_F=0$}
    \State \textbf{break}
  \EndIf
  \State $\alpha_k\gets\norm{\R_k^{(q_k)}}_F^2/\norm{\G_k}_F^2$
  \If{$k=0$ or $\norm{\X_k-\X_{k-1}}_F=0$}
    \State $\gamma_k\gets 0$
  \Else
    \State $\gamma_k\gets-\alpha_k
    \ip{\G_k}{\X_k-\X_{k-1}}/
    \norm{\X_k-\X_{k-1}}_F^2$
  \EndIf
  \State $\X_{k+1}\gets\X_k+\alpha_k\G_k+
  \gamma_k(\X_k-\X_{k-1})$
  \If{the stopping criterion is satisfied}
    \State \textbf{break}
  \EndIf
\EndFor
\end{algorithmic}
\end{algorithm}

\begin{remark}
For a fixed selected index set $\mathcal I_k$, define
\begin{equation*}
 f_k(\mathcal X)
 =
 \frac{1}{2}
 \left\|
 \mathcal P_{\mathcal I_k}
 (\mathcal B-\mathcal A*\mathcal X)
 \right\|_F^2.
\end{equation*}
By the adjoint identity of the $t$-product, its gradient
at $\mathcal X_k$ satisfies
\begin{equation*}
 -\nabla f_k(\mathcal X_k)
 =
 \mathcal A^T*\mathcal R_k^{(q_k)}
 =
 \mathcal G_k.
\end{equation*}
Consequently, the momentum term in
\eqref{eq:hb-iteration} incorporates the preceding
displacement into the current residual-based correction,
thereby exploiting information from consecutive iterations.
\end{remark}


Before establishing the convergence of GRTK-HB,
we first show that the momentum term preserves the
range-space property of the iterates.

\begin{lemma}
\label{lem:hb-range}
Suppose that
\begin{equation}
 \operatorname{unfold}(\mathcal X_{-1})
 =
 \operatorname{unfold}(\mathcal X_0)
 \in
 \operatorname{Range}
 \big(\operatorname{bcirc}(\mathcal A)^T\big).
 \label{eq:hb-initial-range}
\end{equation}
Then all iterates generated by the GRTK-HB method satisfy
\begin{equation*}
 \operatorname{unfold}(\mathcal X_k)
 \in
 \operatorname{Range}
 \big(\operatorname{bcirc}(\mathcal A)^T\big),
 \qquad k\geq0.
\end{equation*}
\end{lemma}

\begin{proof}
Let $M=\operatorname{bcirc}(\mathcal A)$.
The assertion holds for $k=-1$ and $k=0$ by
the initial assumption. Suppose that
\begin{equation*}
 \operatorname{unfold}(\mathcal X_{k-1}),
 \operatorname{unfold}(\mathcal X_k)
 \in\operatorname{Range}(M^T).
\end{equation*}
Since $\operatorname{Range}(M^T)$ is a linear space,
\begin{equation*}
 \operatorname{unfold}(\mathcal S_{k-1})
 =
 \operatorname{unfold}(\mathcal X_k)
 -
 \operatorname{unfold}(\mathcal X_{k-1})
 \in\operatorname{Range}(M^T).
\end{equation*}
Moreover, by the definition of the $t$-product,
\begin{equation*}
 \operatorname{unfold}(\mathcal G_k)
 =
 M^T\operatorname{unfold}(\mathcal R_k^{(q_k)})
 \in\operatorname{Range}(M^T).
\end{equation*}
Consequently, using \eqref{eq:hb-iteration},
\begin{equation*}
 \operatorname{unfold}(\mathcal X_{k+1})
 =
 \operatorname{unfold}(\mathcal X_k)
 +\alpha_k\operatorname{unfold}(\mathcal G_k)
 \nonumber+\gamma_k\operatorname{unfold}(\mathcal S_{k-1})
 \in\operatorname{Range}(M^T).
\end{equation*}
The result follows by mathematical induction.
\end{proof}


Let $\widetilde{\mathcal X}_{k+1}$ denote the basic
GRTK iterate computed from the same current iterate
$\mathcal X_k$, namely,
\begin{equation}
 \widetilde{\mathcal X}_{k+1}
 =
 \mathcal X_k+\alpha_k\mathcal G_k.
 \label{eq:hb-basic-iterate}
\end{equation}
By Theorem~\ref{thm:topq_convergence}, we have
\begin{equation}
 \left\|
 \widetilde{\mathcal X}_{k+1}
 -\mathcal X^\dagger
 \right\|_F^2
 \leq
 (1-\vartheta_*)
 \left\|
 \mathcal X_k-\mathcal X^\dagger
 \right\|_F^2,
 \label{eq:hb-basic-contraction}
\end{equation}
where $\mathcal X^\dagger$ is the minimum-Frobenius-norm
solution and $\vartheta_*$ is the uniform contraction factor
of the basic GRTK method defined in
\eqref{eq:grtk-uniform-contraction}.

From \eqref{eq:hb-iteration} and
\eqref{eq:hb-basic-iterate}, we obtain
\begin{equation}
 \mathcal X_{k+1}
 =
 \widetilde{\mathcal X}_{k+1}
 +\gamma_k(\mathcal X_k-\mathcal X_{k-1}).
 \label{eq:hb-decomposition}
\end{equation}

\begin{lemma}
\label{lem:hb-recurrence}
Let
\begin{equation*}
 \mathcal E_k=\mathcal X_k-\mathcal X^\dagger,
 \qquad
 v_k=\|\mathcal E_k\|_F^2.
\end{equation*}
Suppose that the momentum parameters satisfy
\begin{equation}
 |\gamma_k|\leq\Gamma,
 \qquad k\geq0,
 \label{eq:hb-gamma-bound}
\end{equation}
for some constant $\Gamma\geq0$.
Then, for any $\eta>0$,
\begin{equation}
 v_{k+1}
 \leq
 a_\eta(\Gamma)v_k
 +b_\eta(\Gamma)v_{k-1},
 \label{eq:hb-second-order}
\end{equation}
where
\begin{equation}
\label{eq:hb-a}
 a_\eta(\Gamma)
 =
 (1+\eta)(1-\vartheta_*)
 +2\left(1+\frac{1}{\eta}\right)\Gamma^2,
\end{equation}
\begin{equation}\label{eq:hb-b}
 b_\eta(\Gamma)
 = 2\left(1+\frac{1}{\eta}\right)\Gamma^2.
\end{equation}
\end{lemma}

\begin{proof}
Subtracting $\mathcal X^\dagger$ from both sides of
\eqref{eq:hb-decomposition}, we obtain
\begin{equation*}
 \mathcal E_{k+1}
 =
 \widetilde{\mathcal E}_{k+1}
 +\gamma_k(\mathcal E_k-\mathcal E_{k-1}),
\end{equation*}
where
\[
 \widetilde{\mathcal E}_{k+1}
 =
 \widetilde{\mathcal X}_{k+1}-\mathcal X^\dagger.
\]
For any two tensors $\mathcal U,\mathcal V$ and
any $\eta>0$, Young's inequality gives
\begin{equation*}
 \|\mathcal U+\mathcal V\|_F^2
 \leq
 (1+\eta)\|\mathcal U\|_F^2
 +
 \left(1+\frac{1}{\eta}\right)
 \|\mathcal V\|_F^2.
 \label{eq:hb-young}
\end{equation*}
Applying this inequality and using
\eqref{eq:hb-basic-contraction}, we obtain
\begin{align*}
 v_{k+1}
 \leq
 (1+\eta)(1-\vartheta_*)v_k
 \nonumber+
 \left(1+\frac{1}{\eta}\right)
 |\gamma_k|^2
 \|\mathcal E_k-\mathcal E_{k-1}\|_F^2.
\end{align*}
Furthermore,
\begin{equation*}
 \|\mathcal E_k-\mathcal E_{k-1}\|_F^2
 \leq
 2\|\mathcal E_k\|_F^2
 +2\|\mathcal E_{k-1}\|_F^2
 =
 2(v_k+v_{k-1}).
\end{equation*}
Combining this estimate with
\eqref{eq:hb-gamma-bound} gives
\begin{align*}
 v_{k+1}
 \leq
 \left[
 (1+\eta)(1-\vartheta_*)
 +2\left(1+\frac{1}{\eta}\right)\Gamma^2
 \right]v_k
 \nonumber+
 2\left(1+\frac{1}{\eta}\right)
 \Gamma^2v_{k-1}.
\end{align*}
This proves \eqref{eq:hb-second-order}.
\end{proof}


\begin{theorem}
\label{thm:hblinear}
Suppose that the tensor system is consistent,
$\operatorname{bcirc}(\mathcal A)$ has positive rank,
and the initial iterate satisfies
\eqref{eq:hb-initial-range}.
Let $\mathcal X^\dagger$ be the minimum-Frobenius-norm
solution of the tensor system, and let
$0<\vartheta_*\leq1$ be the uniform contraction factor
defined in \eqref{eq:grtk-uniform-contraction}.
If there exists a constant $\Gamma\geq0$ such that
\begin{equation*}
 \sup_{k\geq0}|\gamma_k|
 \leq\Gamma<\Gamma_\star,
 \label{eq:hb-uniform-condition}
\end{equation*}
where
\begin{equation*}
 \Gamma_\star
 =
 \frac{1-\sqrt{1-\vartheta_*}}{2},
 \label{eq:hb-gamma-star}
\end{equation*}
then the GRTK-HB method converges linearly to
$\mathcal X^\dagger$. More precisely, there exist
constants $C>0$ and $\rho\in(0,1)$ such that
\begin{equation}
 \|\mathcal X_k-\mathcal X^\dagger\|_F^2
 \leq C\rho^k,
 \qquad k\geq0.
 \label{eq:hb-linear-bound}
\end{equation}
\end{theorem}

\begin{proof}
If $\Gamma=0$, the result follows directly from
Theorem~\ref{thm:topq_convergence}. We therefore consider
$\Gamma>0$.

First suppose that $0<\vartheta_*<1$.
In Lemma~\ref{lem:hb-recurrence}, choose
\begin{equation*}
 \eta=
 \frac{2\Gamma}{\sqrt{1-\vartheta_*}}.
 \label{eq:hb-eta}
\end{equation*}
Using \eqref{eq:hb-a} and \eqref{eq:hb-b}, we obtain
\begin{align*}
 1-a_\eta(\Gamma)-b_\eta(\Gamma)=
 \vartheta_*
 -\eta(1-\vartheta_*)
 -4\left(1+\frac{1}{\eta}\right)\Gamma^2
 \nonumber=
 \vartheta_*
 -4\Gamma\sqrt{1-\vartheta_*}
 -4\Gamma^2.
 \label{eq:hb-stability}
\end{align*}
By the assumption $\Gamma<\Gamma_\star$,
\begin{equation*}
 4\Gamma^2
 +4\Gamma\sqrt{1-\vartheta_*}
 -\vartheta_*<0.
\end{equation*}
Consequently,
\begin{equation}
 a_\eta(\Gamma)+b_\eta(\Gamma)<1.
 \label{eq:hb-ab-condition}
\end{equation}

If $\vartheta_*=1$, then
\begin{equation*}
 a_\eta(\Gamma)=b_\eta(\Gamma)
 =
 2\left(1+\frac{1}{\eta}\right)\Gamma^2.
\end{equation*}
Since $\Gamma<1/2$, we can choose $\eta>0$
sufficiently large so that
\eqref{eq:hb-ab-condition} also holds.

In either case, the characteristic polynomial associated
with the recurrence \eqref{eq:hb-second-order} is
\begin{equation*}
 p(\lambda)
 =
 \lambda^2-a_\eta(\Gamma)\lambda-b_\eta(\Gamma).
\end{equation*}
Its two roots are
\begin{equation*}
 \lambda_{\pm}
 =
 \frac{
 a_\eta(\Gamma)
 \pm
 \sqrt{a_\eta(\Gamma)^2+4b_\eta(\Gamma)}
 }{2}.
\end{equation*}
Since $a_\eta(\Gamma),b_\eta(\Gamma)\geq0$ and
$a_\eta(\Gamma)+b_\eta(\Gamma)<1$, both roots
have modulus strictly smaller than one.

Therefore, the second-order recurrence
\eqref{eq:hb-second-order} is linearly stable.
It follows that there exist constants $C>0$ and
$\rho\in(0,1)$ such that
\begin{equation*}
 v_k\leq C\rho^k.
\end{equation*}
Recalling that
$v_k=\|\mathcal X_k-\mathcal X^\dagger\|_F^2$
establishes \eqref{eq:hb-linear-bound}.
\end{proof}


\section{Numerical experiments}\label{S4}
In this section, the proposed greedy residual tensor Kaczmarz
method (denoted by GRTK) and its heavy-ball variant
(denoted by GRTK-HB) are compared with the randomized Kaczmarz
method \cite{MaMolitor2022} (denoted by TRK), the sampling
Kaczmarz-Motzkin method \cite{Niu2025} (denoted by TSKM)
and the almost-maximal residual block Kaczmarz method
\cite{Zhong2024} (denoted by TBEM) for tensor linear systems.
For both GRTK and GRTK-HB, the number of selected rows $q_k$
is adaptively determined according to \eqref{eq:grtk-adaptive-q}.
All methods are implemented under the same t-product model for
each test. The relative solution error is measured by
\begin{equation*}\label{eq:rse}
 \RSE_k=\frac{\norm{\X_k-\X^\dagger}_F}
              {\norm{\X^\dagger}_F}.
\end{equation*}
For image restoration, the peak signal-to-noise ratio is computed as
\begin{equation*}\label{eq:psnr}
 \PSNR=10\log_{10}\left(\frac{X_{\max}^2}{\mathrm{MSE}}\right),
\end{equation*}
where $X_{\max}$ is the maximum intensity over all channels and MSE is
the mean squared error between the reference and reconstructed images.
The convergence plots use $\log_{10}(\RSE)$ against the iteration count.
\begin{example}
In this experiment, random consistent tensor systems are considered.
The coefficient tensor $\mathcal{A}\in\mathbb{R}^{m\times l\times n}$
and the exact solution tensor
$\mathcal{X}_*\in\mathbb{R}^{l\times p\times n}$ are used to construct
the associated right-hand-side tensor
$\mathcal{B}=\mathcal{A}*\mathcal{X}_*$.
For the overdetermined cases ($m>l$), $\mathcal{A}$ and
$\mathcal{X}_*$ are sampled independently from the standard
normal distribution. The maximum number of iterations is 5000,
and the TSKM sample size is $\lceil\sqrt{m}\rceil$.
For the underdetermined cases ($m<l$), the coefficient tensor
and the minimum-norm solution are constructed in the Fourier
domain, with a prescribed condition number of 10 for each
Fourier slice of the coefficient tensor. The TSKM sample size
is $\lceil0.1m\rceil$, and the maximum number of iterations
is 10000. For both cases, the zero tensor is taken as the
initial iterate, and the stopping tolerance is $10^{-6}$.
\end{example}

\begin{table*}[htbp]
\centering
\caption{Numerical results for the overdetermined tensor systems.}
\label{tab:overresults}
\setlength{\tabcolsep}{3.2pt}
\renewcommand{\arraystretch}{1.08}
\resizebox{\textwidth}{!}{%
\begin{tabular}{cccc|cc|cc|cc|cc|cc}
\toprule
 $m$ & $\ell$ & $n_3$ & $p$ & \multicolumn{2}{c|}{TRK} & \multicolumn{2}{c|}{TSKM} & \multicolumn{2}{c|}{TBEM} & \multicolumn{2}{c|}{GRTK} & \multicolumn{2}{c}{GRTK-HB} \\
\cmidrule(lr){5-14}
 &  &  &  & IT & CPU (s) & IT & CPU (s) & IT & CPU (s) & IT & CPU (s) & IT & CPU (s) \\
\midrule
 100 & 40 & 10 & 40 & 3645 & 3.2152 & 1890 & 1.8127 & 838 & 1.4384 & 102 & 0.2469 & 54 & 0.1241 \\
 120 & 60 & 5 & 40 & 5000 & 2.8296 & 3777 & 2.9884 & 1655 & 1.7119 & 142 & 0.2078 & 69 & 0.1367 \\
200 & 60 & 10 & 40 & 3476 & 8.4493 & 2000 & 5.1177 & 599 & 1.8748 & 57 & 0.2665 & 38 & 0.1943 \\
 250 & 60 & 20 & 50 & 2648 & 18.4997 & 1724 & 12.5955 & 354 & 3.3105 & 47 & 0.6123 & 29 & 0.4067 \\
 300 & 80 & 10 & 60 & 4037 & 22.0603 & 2421 & 13.8000 & 535 & 3.8470 & 55 & 0.5675 & 31 & 0.3343 \\
 400 & 100 & 5 & 60 & 4666 & 15.7503 & 2803 & 10.0501 & 655 & 2.7907 & 45 & 0.3119 & 31 & 0.2079 \\
\bottomrule
\end{tabular}%
}
\end{table*}

\begin{table*}[htbp]
\centering
\caption{Numerical results for the underdetermined tensor systems.}
\label{tab:underresults}
\setlength{\tabcolsep}{3.2pt}
\renewcommand{\arraystretch}{1.08}
\resizebox{\textwidth}{!}{%
\begin{tabular}{cccc|cc|cc|cc|cc|cc}
\toprule
$m$ & $\ell$ & $n_3$ & $p$ & \multicolumn{2}{c|}{TRK} & \multicolumn{2}{c|}{TSKM} & \multicolumn{2}{c|}{TBEM} & \multicolumn{2}{c|}{GRTK} & \multicolumn{2}{c}{GRTK-HB} \\
\cmidrule(lr){5-14}
  &  &  &  & IT & CPU (s) & IT & CPU (s) & IT & CPU (s) & IT & CPU (s) & IT & CPU (s) \\
\midrule
 20 & 100 & 5 & 10  & 5300 & 1.3117 & 3743 & 0.8888 & 1875 & 0.5428 & 433 & 0.1917 & 144 & 0.0732 \\
 30 & 150 & 5 & 30  & 7034 & 4.2601 & 4559 & 2.7838 & 2491 & 1.7183 & 476 & 0.5408 & 143 & 0.1768 \\
 30 & 200 & 5 & 30  & 7782 & 5.6786 & 4695 & 3.4789 & 2587 & 1.9710 & 479 & 0.5828 & 141 & 0.2223 \\
 40 & 200 & 5 & 50  & 10000 & 11.8483 & 6021 & 7.4464 & 3161 & 3.9725 & 420 & 0.8434 & 137 & 0.3316 \\
 40 & 250 & 7 & 50  & 9557 & 26.3326 & 5882 & 17.0853 & 2908 & 8.2318 & 428 & 1.9028 & 155 & 0.8235 \\
 50 & 250 & 7 & 50 & 10000 & 29.2322 & 7213 & 21.4785 & 3299 & 10.1115 & 386 & 1.8013 & 138 & 0.7736 \\
\bottomrule
\end{tabular}%
}
\end{table*}

In Tables~\ref{tab:overresults} and~\ref{tab:underresults},
the number of iterations and the CPU time of the five
algorithms are summarized for overdetermined and
underdetermined systems, respectively, under different
problem sizes.

\begin{figure}[htbp]
\subfigure[100 $\times$ 40 $\times$ 10 $\times$40]{
\includegraphics[height=5.5cm]{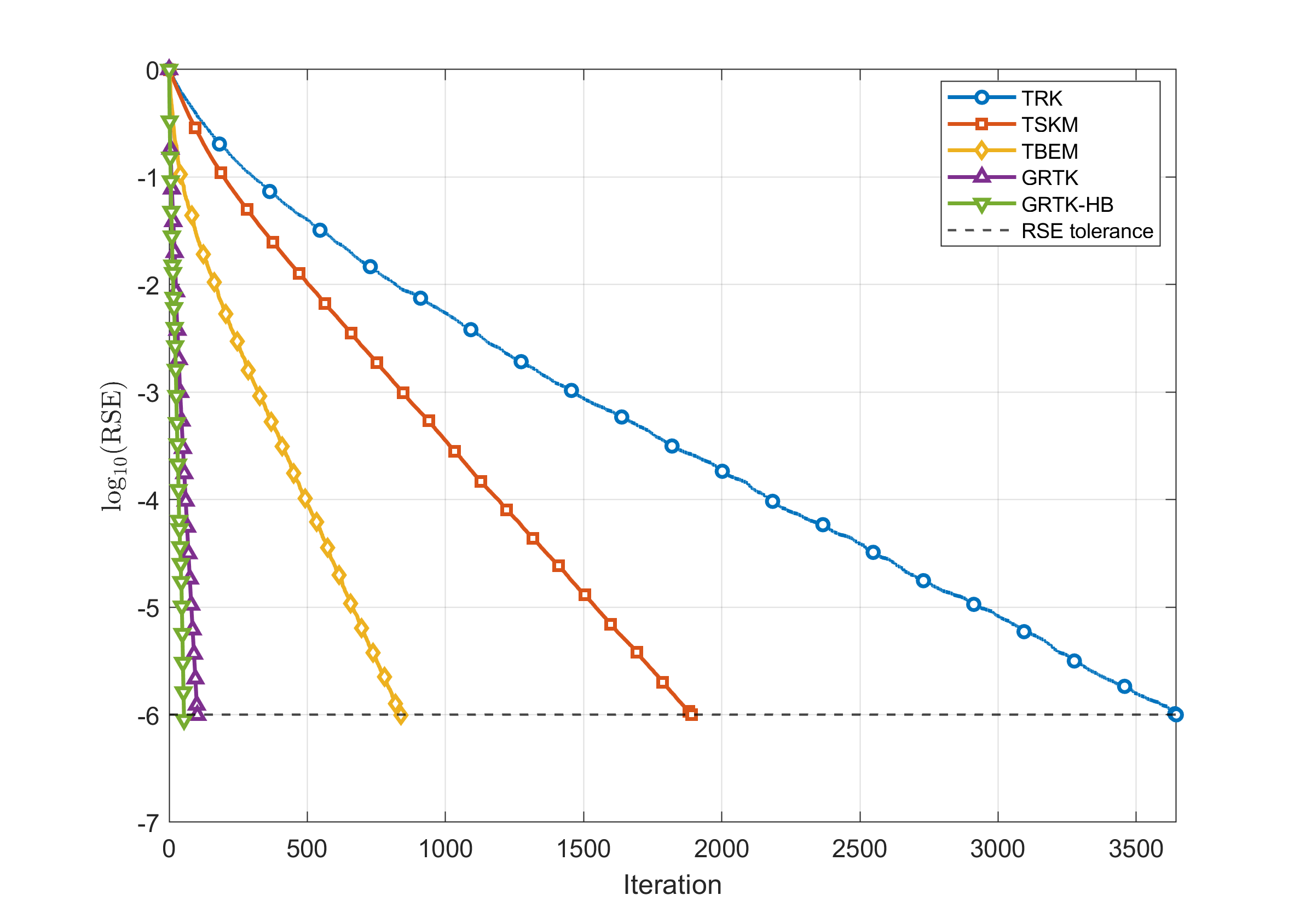}
}
\subfigure[120 $\times$ 60 $\times$ 5 $\times$40]{
\includegraphics[height=5.5cm]{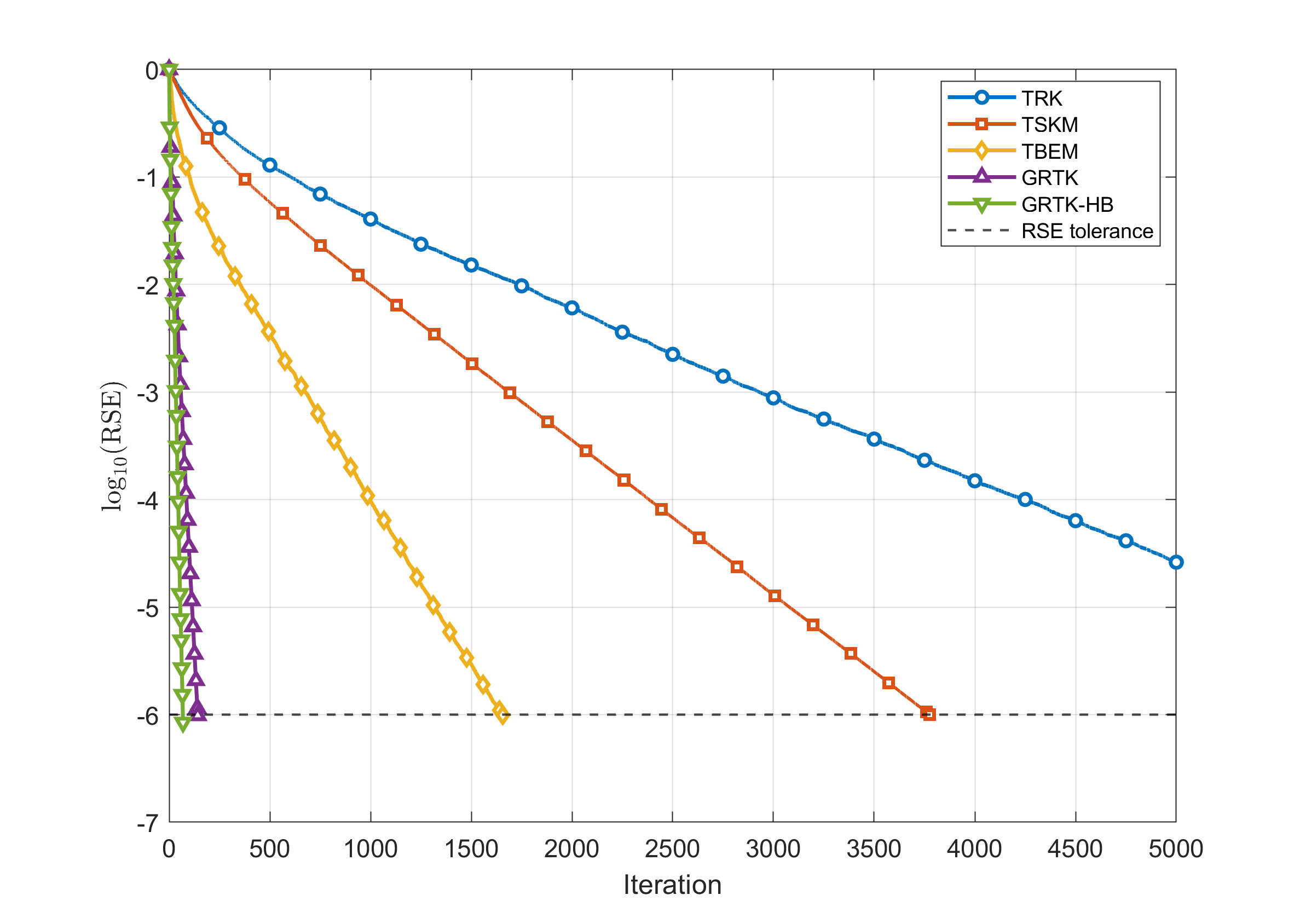}
}
\caption{Convergence curves for five methods for overdetermined tensors}\label{fig:random-over}
\end{figure}

From Tables~\ref{tab:overresults} and~\ref{tab:underresults}, it reported that the number of iterations (IT) and the CPU times (CPU) of greedy residual tensor Kaczmarz methods and its heavy-ball variant are smaller than other three methods. The greedy residual tensor Kaczmarz methods
with heavy ball momentum is the fastest.

\begin{figure}[htbp]
\subfigure[20 $\times$ 100 $\times$ 5 $\times$ 10]{
\includegraphics[height=5.5cm]{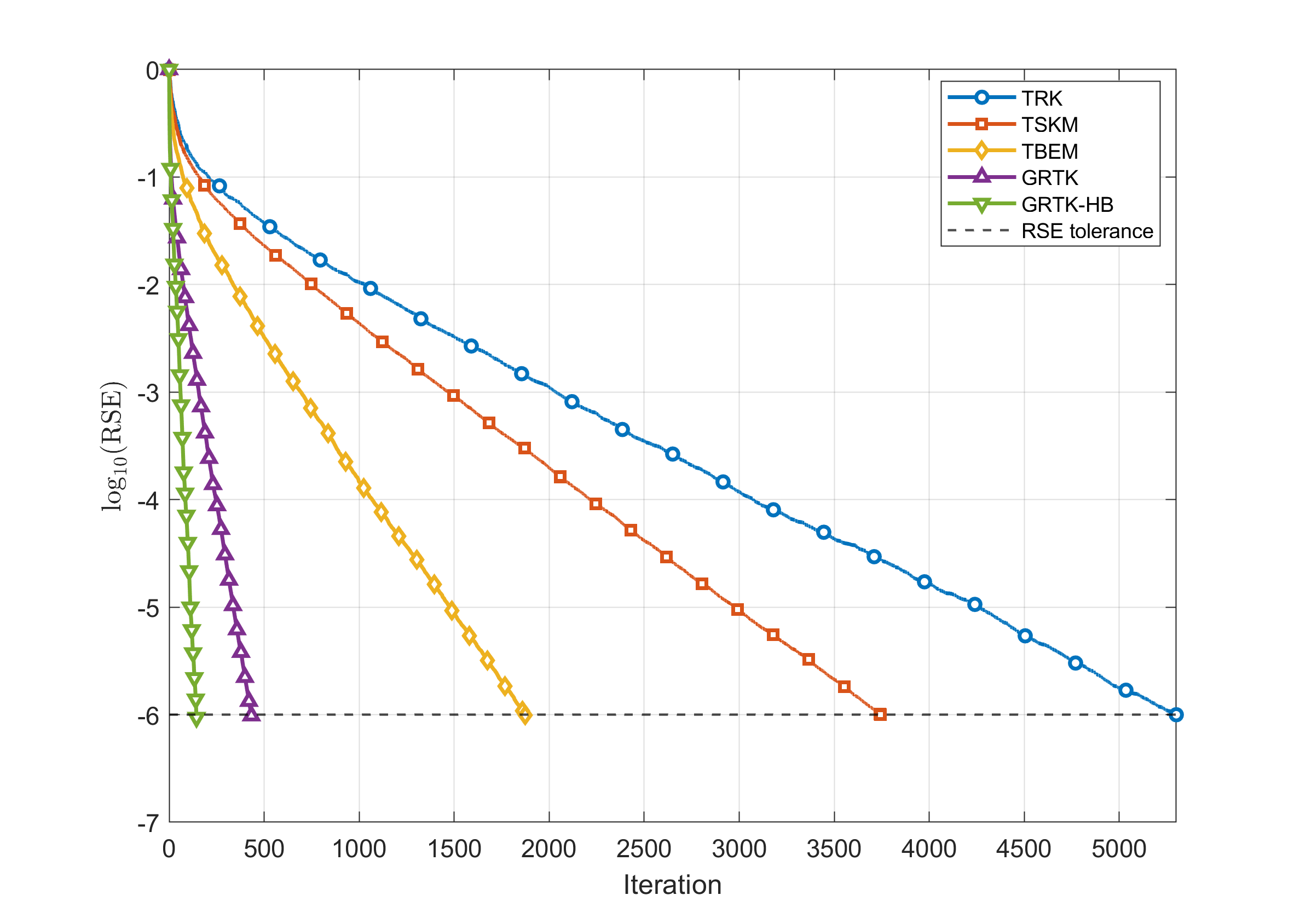}
}
\subfigure[40 $\times$ 250 $\times$ 7 $\times$50]{
\includegraphics[height=5.5cm]{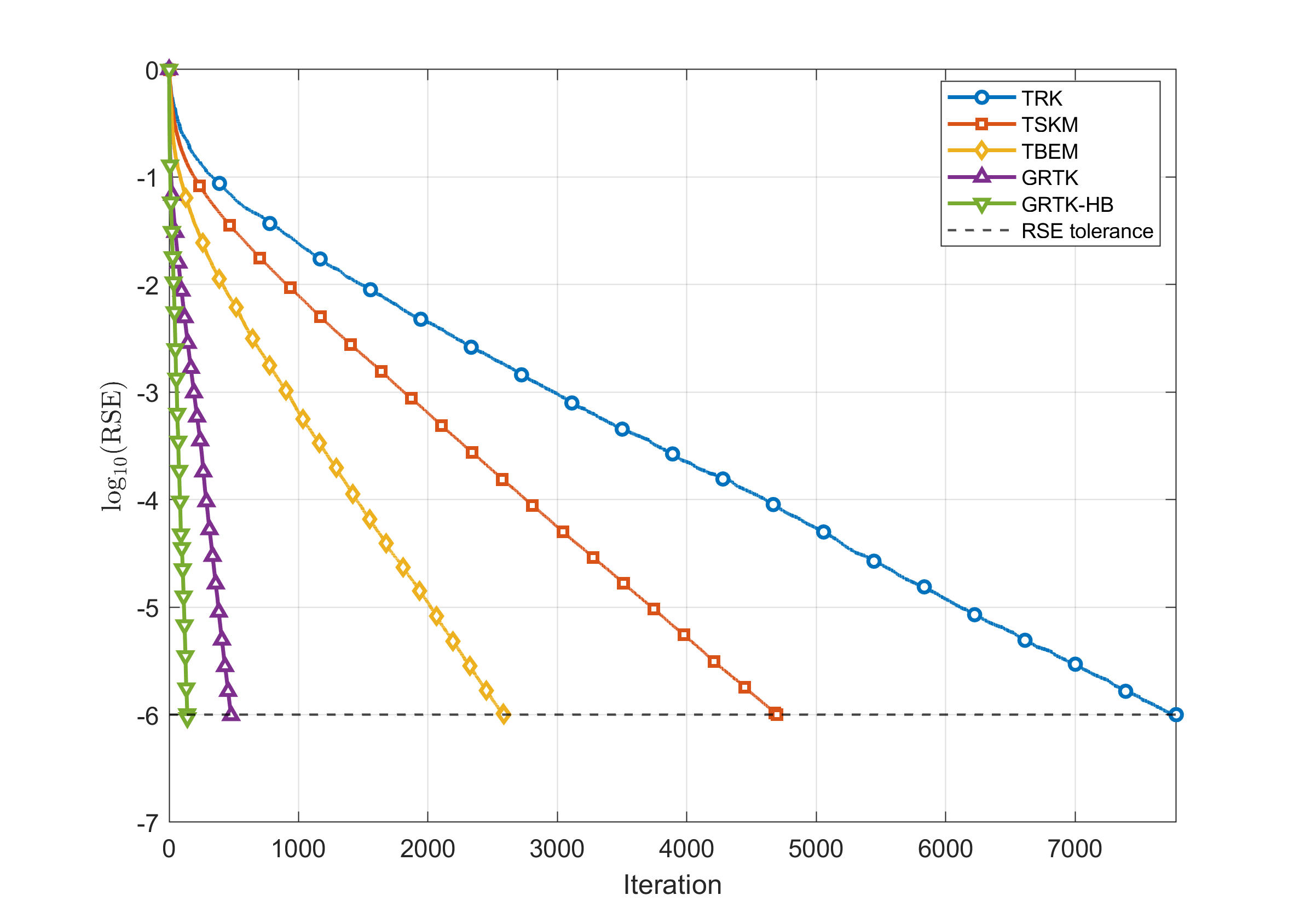}
}
\caption{Convergence curves for five methods for underdetermined tensors}\label{fig:random-under}
\end{figure}

In Figures~\ref{fig:random-over} and~\ref{fig:random-under}, the curves of the relative error versus the number of iterations are depicted for the five methods, respectively.

From Figures~\ref{fig:random-over} and~\ref{fig:random-under}, it is observed that the two greedy residual tensor Kaczmarz methods converge
significantly faster than the existing methods, while the greedy residual tensor Kaczmarz method
with heavy ball momentum exhibits even superior performance with the relative error decreasing most rapidly.

\begin{example}
In this experiment, we evaluate the methods on four standard test
images: House, Garden, Airplane, and Peppers. The grayscale House
image is represented as a tensor of size $308\times1\times308$,
while the three color images are represented as tensors of size
$308\times3\times308$. The image deblurring model is
\begin{equation*}
 \B=\A*\X^\dagger,
\end{equation*}
where $\A\in\mathbb R^{308\times308\times308}$ is constructed from a
separable Gaussian blur operator with a Toeplitz representation.
The Gaussian standard deviation is $\sigma=1.50$, and the
truncation radius of the Toeplitz factor is 5.
The maximum number of iterations is 400, and the relative
error tolerance is $10^{-6}$. For TSKM, the sampling ratio
is 0.10, and the TBEM threshold parameter is 0.95.
No additive Gaussian noise is introduced; the Gaussian kernel
specifies the blur point-spread function.
\end{example}

\begin{table}[htbp]
\centering
\caption{PSNR values (dB) of five methods for the four image-deblurring tests.}
\label{tab:imagepsnr}
\begin{tabular}{lccccc}
\toprule
Image & TRK & TSKM & TBEM & GRTK & GRTK-HB\\
\midrule
House    & 18.6219 & 26.1253 & 23.3488 & 40.1916 & \textbf{42.3955}\\
Garden   & 18.6779 & 25.0981 & 23.2500 & 35.7939 & \textbf{38.9283}\\
Airplane & 16.3141 & 22.8017 & 20.4573 & 38.4485 & \textbf{40.4344}\\
Peppers  & 19.4717 & 27.0449 & 23.9558 & 38.7279 & \textbf{41.3645}\\
\bottomrule
\end{tabular}
\end{table}

The PSNR values of the reconstructed images are listed in
Table~\ref{tab:imagepsnr}. For all four images, GRTK and GRTK-HB
produce substantially higher PSNR values than TRK, TSKM, and TBEM.
GRTK-HB achieves the highest PSNR for each image. In particular,
GRTK-HB improves the PSNR over GRTK by approximately 2.20 dB
for House, 3.13 dB for Garden, 1.99 dB for Airplane, and
2.64 dB for Peppers.

\begin{figure}[!htbp]
\centering
\includegraphics[height=10cm]{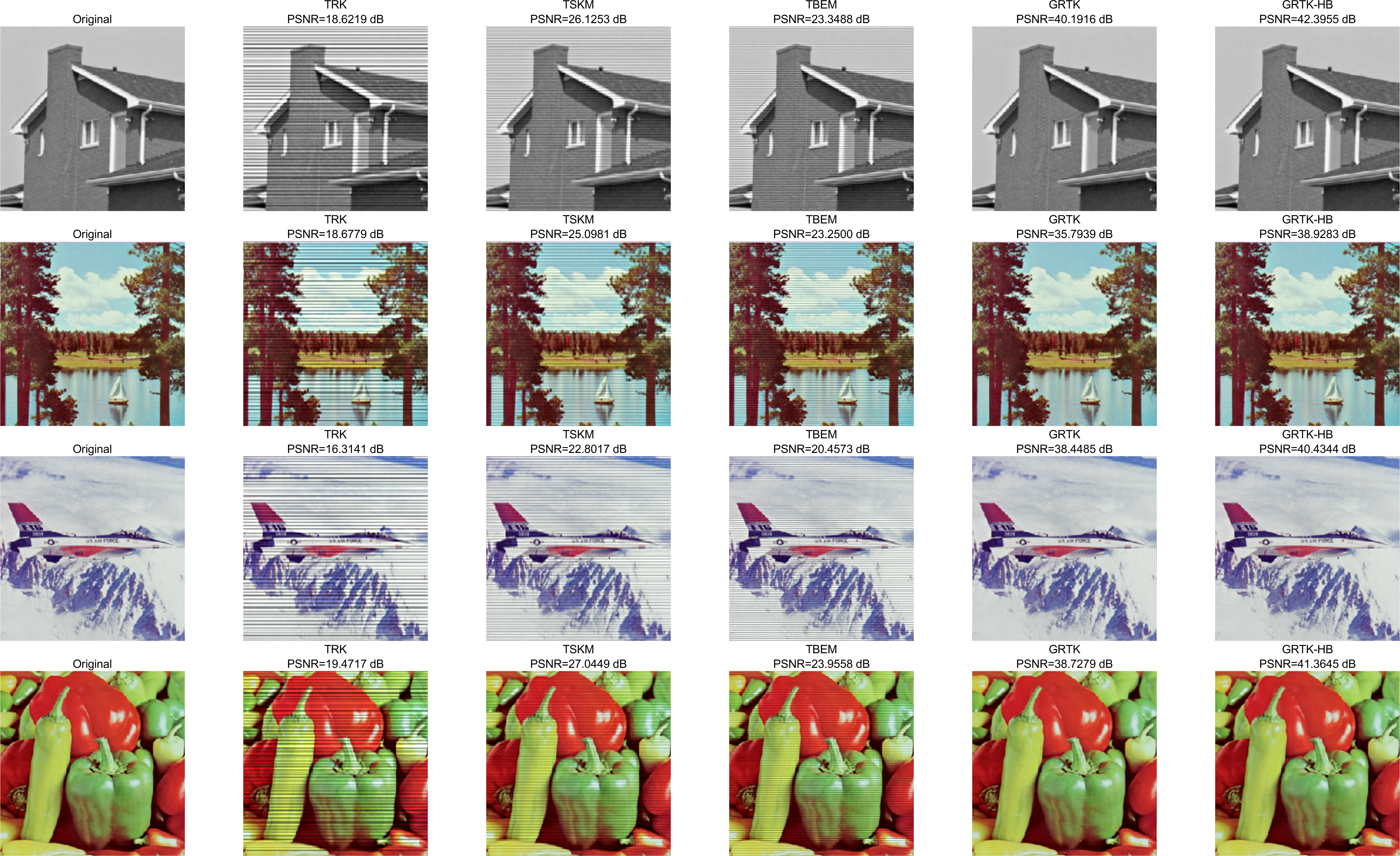}
\caption{The original clean image sequence and the recovered results of five methods.}\label{fig:all_restoration_comparisons}
\end{figure}

In Figure~\ref{fig:all_restoration_comparisons}, the image recovery results of five methods are presented. From Figure~\ref{fig:all_restoration_comparisons}, it is seen that the PSNR values of the two proposed methods are significantly
higher than those of the other three methods. The heavy-ball variant provides a further improvement in the displayed reconstruction quality. 

\begin{figure}[htbp]
\subfigure[House]{
\includegraphics[height=5.5cm]{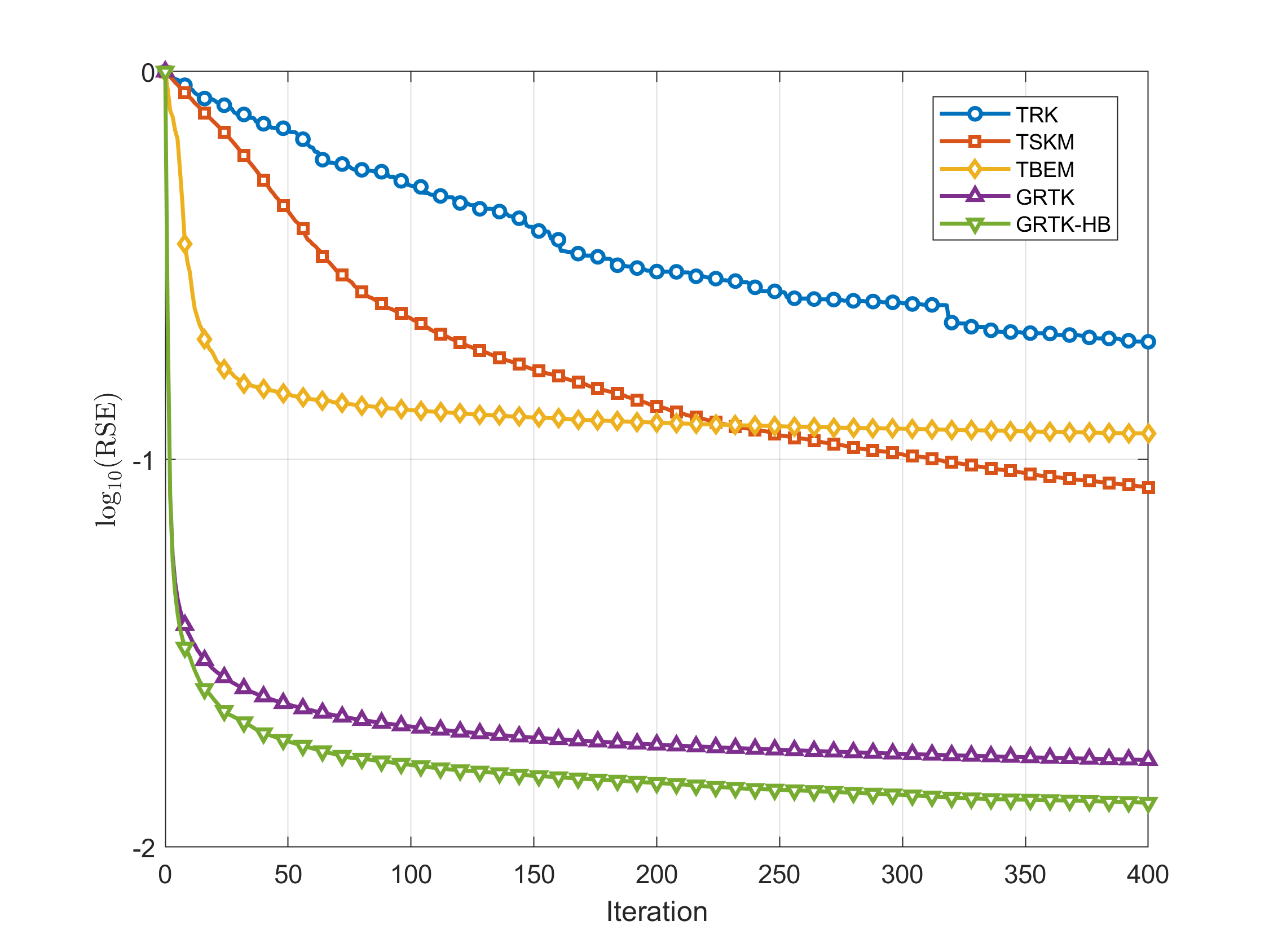}
}
\subfigure[Garden]{
\includegraphics[height=5.5cm]{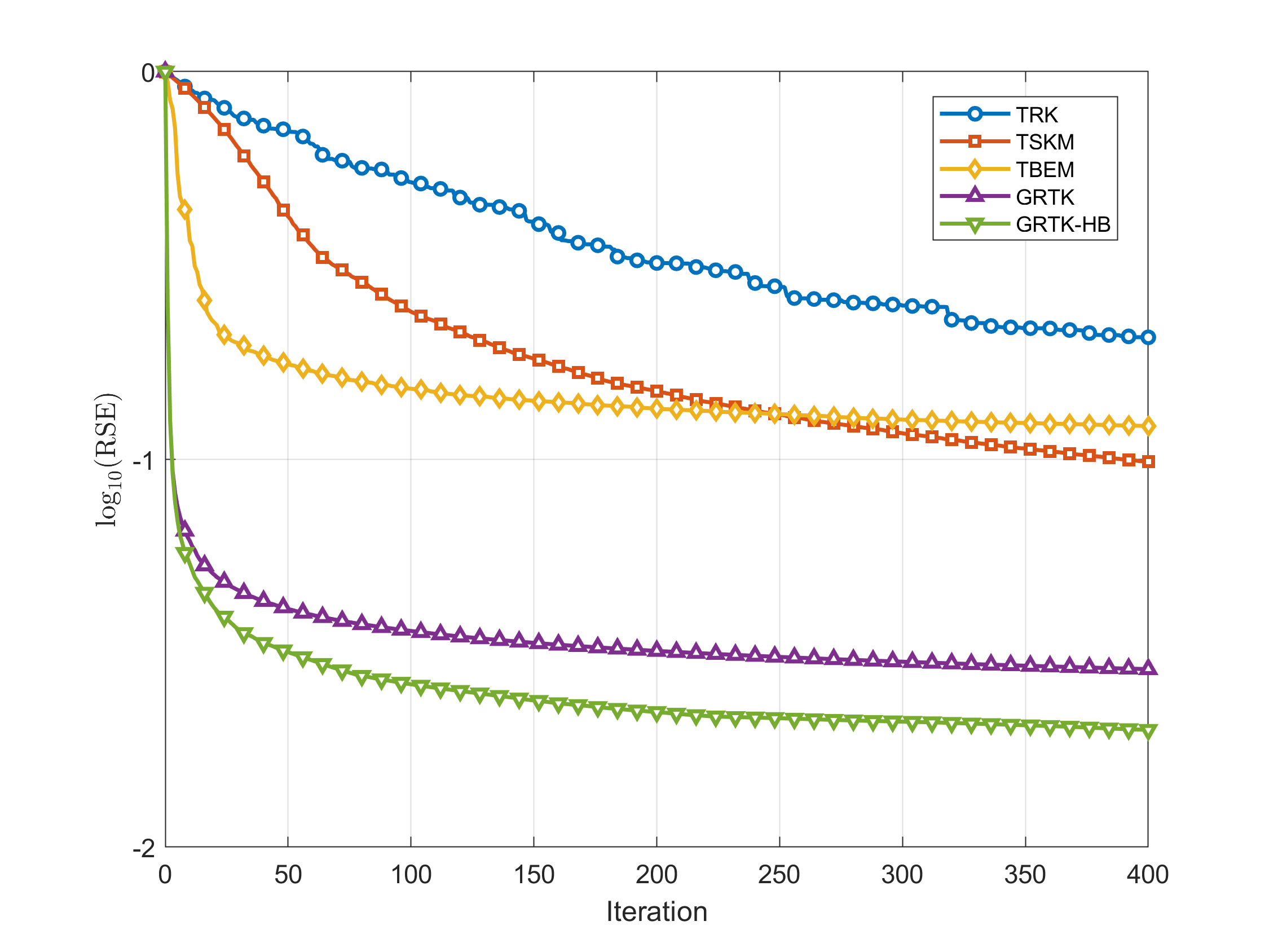}
}
\subfigure[Airplane]{
\includegraphics[height=5.5cm]{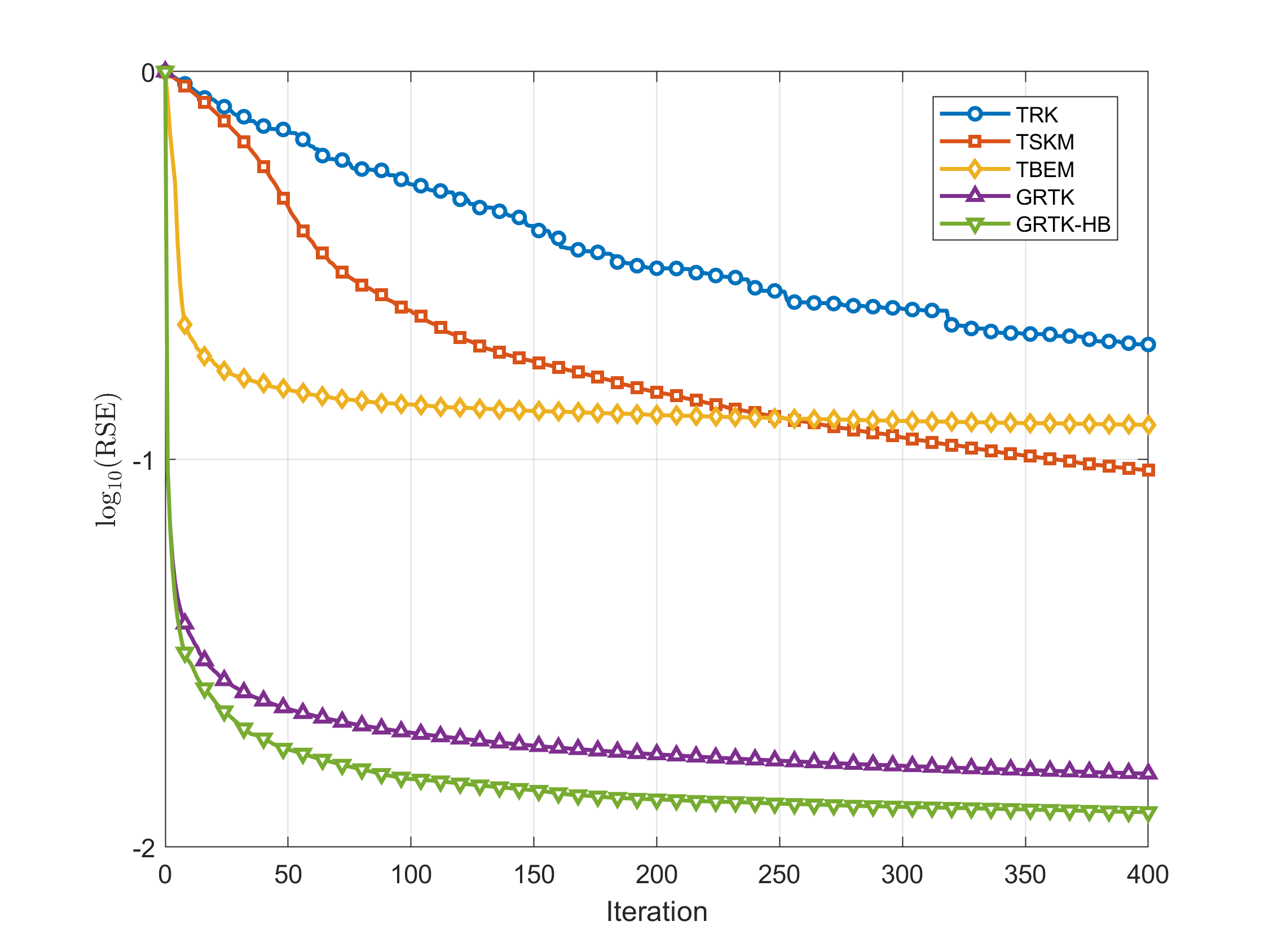}
}
\subfigure[Peppers]{
\includegraphics[height=5.5cm]{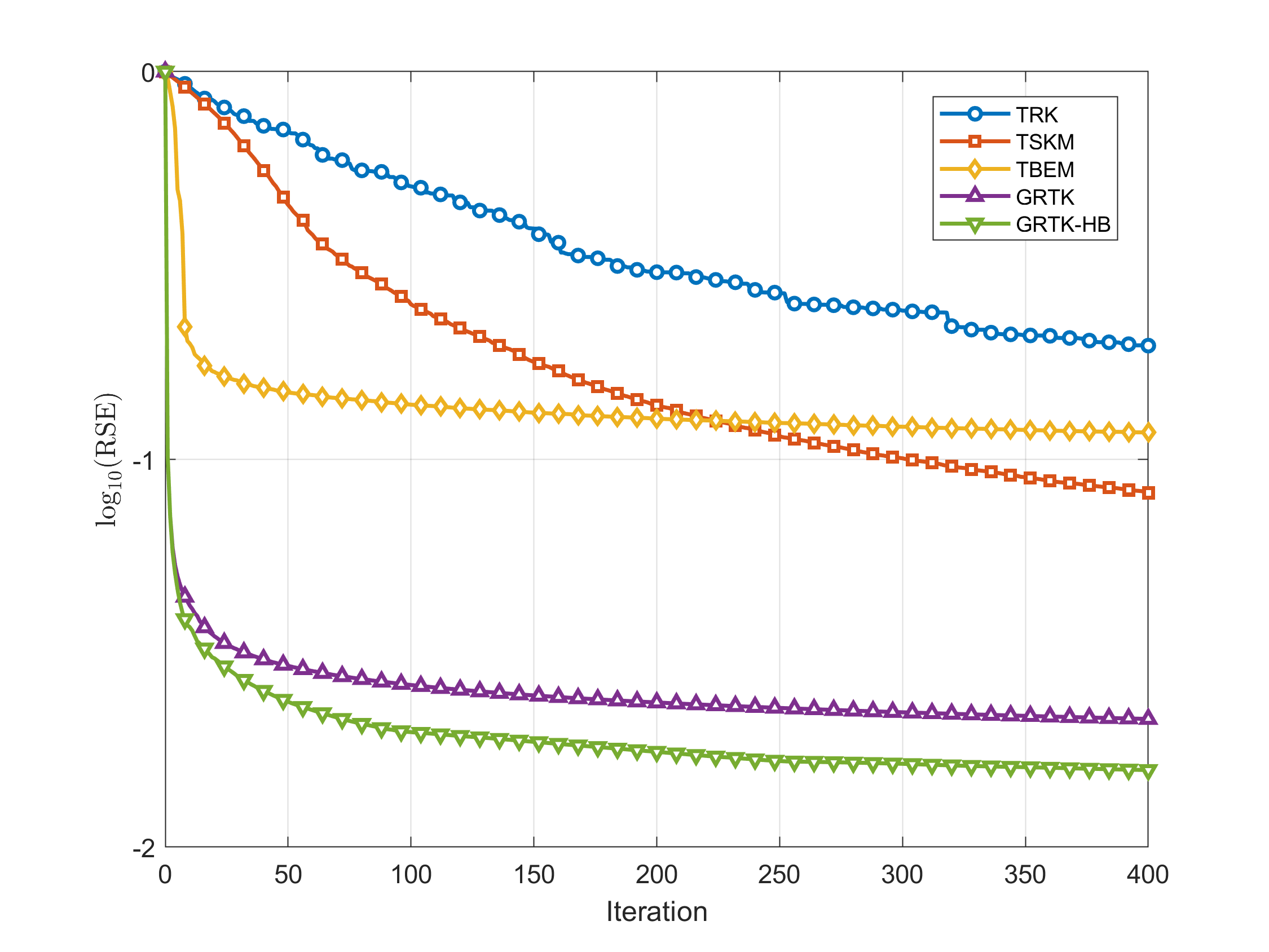}
}
\caption{Convergence curves for five methods on
the data of four Image}\label{fig:imageconvergence}
\end{figure}

In Figure~\ref{fig:imageconvergence}, the curves of the relative error versus the number of iterations  for all four images are depicted for the five methods, respectively.

From Figure~\ref{fig:imageconvergence}, it is demonstrated that the two greedy residual tensor Kaczmarz method achieve faster convergence compared with the existing methods. Further, the variant incorporating heavy-ball momentum delivers an even better performance, yielding the steepest decay of the relative error.

\begin{example}
In this experiment, the hyperspectral image ``Urban''
\cite{Zou2025} is considered. The original image
$\mathcal{X}_{\text{ori}}\in\mathbb{R}^{307\times307\times162}$
is resized and rearranged to form the tensor
$\mathcal{X}_*\in\mathbb{R}^{308\times162\times308}$.
The coefficient tensor
$\mathcal{A}\in\mathbb{R}^{308\times308\times308}$
and the right-hand-side tensor $\mathcal{B}$ are generated
following the same setting as in Example 4.2.
The Gaussian standard deviation is $\sigma=1.50$, and the
truncation radius of the Toeplitz factor is 5.
The false-color images and the corresponding PSNR values
are obtained from spectral bands 110, 70, and 30.
The maximum number of iterations is 250, and the stopping
tolerance for the full-cube RSE
is 0.17. For TSKM, the sampling ratio is 0.10, and the
TBEM threshold parameter is 0.95.
\end{example}

In Table~\ref{tab:urbanpsnr}, the PSNR values (dB) and number of iterations (IT) of the five methods on the displayed Urban data are reported. 

\begin{table}[htbp]
\centering
\caption{PSNR values (dB) and iteration counts (IT) of five methods on the displayed Urban data.}
\label{tab:urbanpsnr}
\begin{tabular}{lccccc}
\toprule
Method & TRK & TSKM & TBEM & GRTK & GRTK-HB\\
\midrule
PSNR (dB) & 21.6798 & 27.0750 & 27.3031 & 27.7672 & \textbf{27.8725}\\
IT & 250 & 250 & 105 & \textbf{7} & \textbf{5}\\
\bottomrule
\end{tabular}
\end{table}

From Table~\ref{tab:urbanpsnr}, GRTK and GRTK-HB require
only 7 and 5 iterations, respectively, to reach the prescribed
tolerance, compared with 105 iterations for TBEM, while TRK
and TSKM reach the maximum number of iterations (250). Moreover, the two proposed methods achieve
higher PSNR values than the other three methods, with
GRTK-HB yielding the highest PSNR of 27.8725 dB.

\begin{figure}[htbp]
\centering
\insertfigure[width=0.80\linewidth]{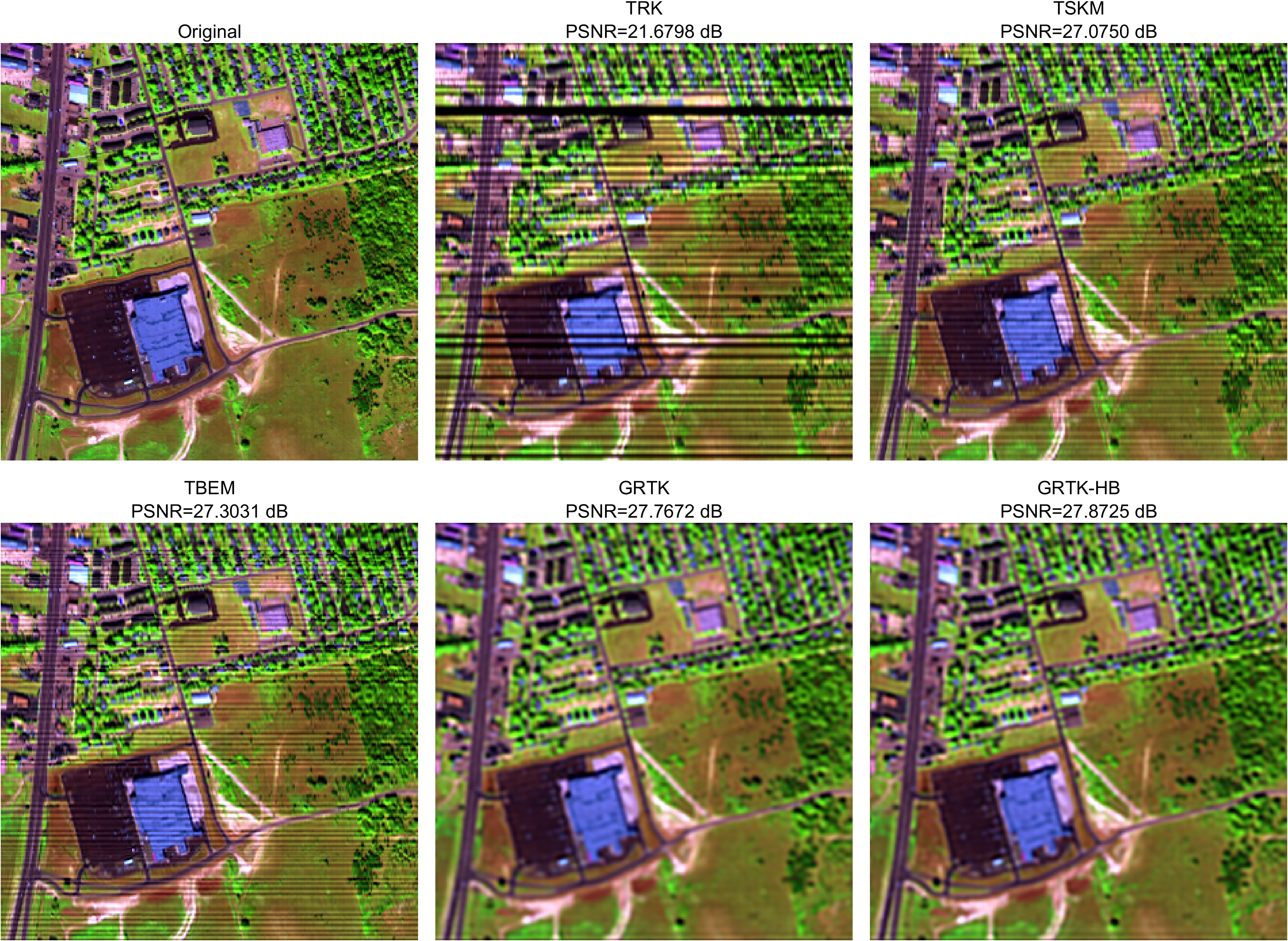}
\caption{The original clean image sequence and the recovered results of five methods.}
\label{fig:urban-recovery}
\end{figure}

In Figure~\ref{fig:urban-recovery}, the image recovery results of five methods are presented. From Figure~\ref{fig:urban-recovery}, it is oberserved that the PSNR values of the two proposed methods are significantly
higher than those of the other three methods. The heavy-ball variant provides a further improvement in the displayed reconstruction quality. 

\begin{figure}[htbp]
\centering
\insertfigure[width=0.80\linewidth]{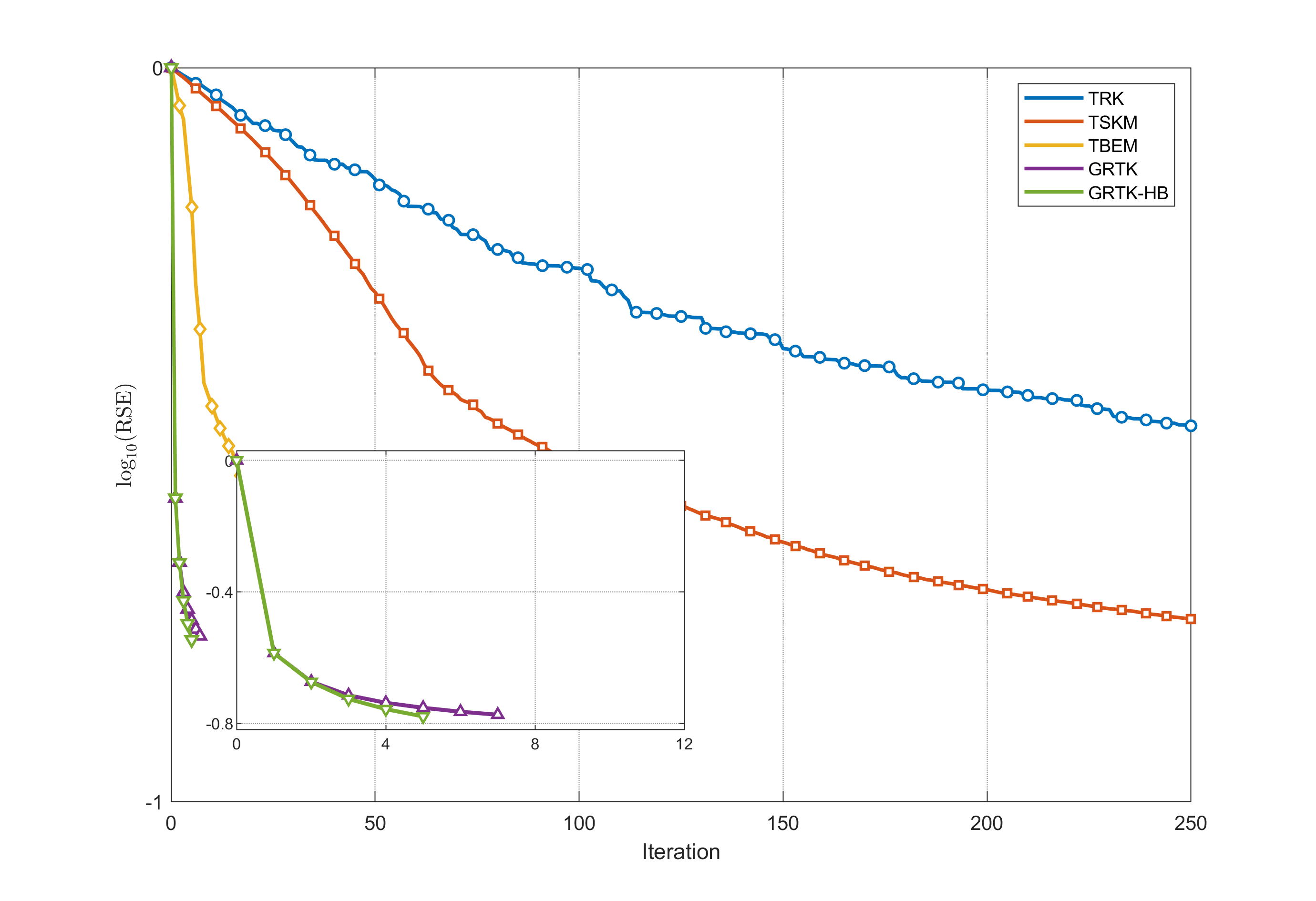}
\caption{Comparison of the relative error versus iterations for five methods on
the image data.}
\label{fig:urban-convergence}
\end{figure}

In Figure~\ref{fig:urban-convergence}, the curves of the relative error versus the number of iterations are depicted for the five methods, respectively.
From Figure~\ref{fig:urban-convergence}, it is oberserved that the two greedy residual tensor Kaczmarz methods achieve faster convergence compared with the existing methods. Further, the variant incorporating heavy-ball momentum needs fewer iterations to achieve the analogous relative error.

\section{Conclusion}\label{S5}
A class of greedy residual tensor Kaczmarz methods is presented for
consistent tensor linear systems under the t-product. An adaptive
row selection strategy is developed to balance the captured residual
energy and the estimated computational cost. Linear convergence
of the basic method and conditional linear convergence of its
heavy-ball variant are established. The numerical experiments
further demonstrate the efficiency of the proposed methods
in terms of the number of iterations and CPU time. Extensions to noisy or inconsistent tensor systems will be investigated on future work.

\section*{Funding}
This work is subsidized by NSFC (No. 11971354)

\section*{Data Availability}
The data that support the findings of this study are available upon reasonable request from the authors.

\section*{Competing Interest declaration}

The authors declare that there are no conflicts of interest.

\end{document}